\documentclass[11pt,letterpaper]{article}
\usepackage[margin=0.92in,top=0.72in,bottom=0.70in]{geometry}
\usepackage{amsmath,amssymb,amsthm,mathtools,booktabs,graphicx}
\usepackage{lmodern,microtype}
\usepackage{placeins,float,needspace}
\usepackage{tikz}
\usetikzlibrary{arrows.meta,calc}
\usepackage[colorlinks=true,linkcolor=blue!40!black,citecolor=blue!40!black,urlcolor=blue!40!black]{hyperref}
\hypersetup{pdftitle={Toric dimers and Schur positivity},
 pdfauthor={Pavlo Pylyavskyy},pdfkeywords={toric dimers, total positivity, Schur positivity, affine type A}}
\definecolor{ink}{HTML}{242B32}
\definecolor{colA}{HTML}{176E9C}
\definecolor{colB}{HTML}{BC521F}
\definecolor{colC}{HTML}{24765D}
\definecolor{wire}{HTML}{B8BFC3}
\definecolor{lightink}{HTML}{59646B}
\definecolor{violet}{HTML}{725397}
\newcommand{\N}{\mathbb N}
\newcommand{\Z}{\mathbb Z}
\newcommand{\ew}{\mathbf w}
\newcommand{\mm}{\mathbf m}
\newcommand{\wt}{\operatorname{wt}}
\newtheoremstyle{noteplain}{6pt}{5pt}{\normalfont}{}{\bfseries}{.}{.45em}{}
\theoremstyle{noteplain}
\newtheorem{thm}{Theorem}[section]
\newtheorem{example}[thm]{Example}
\newtheorem{conj}[thm]{Conjecture}
\newtheorem{prop}[thm]{Proposition}
\newtheorem{cor}[thm]{Corollary}
\newtheorem{lem}[thm]{Lemma}
\newcommand{\papersection}{\FloatBarrier\section}
\newcommand{\figtext}[1]{\small #1}
\newcommand{\figcap}[1]{\caption{\figtext{#1}}}
\newcommand{\drawsiteedge}[3]{%
  \pgfmathtruncatemacro{\dx}{ifthenelse(#3==1,1,0)}
  \pgfmathtruncatemacro{\dy}{ifthenelse(#3==2,1,0)}
  \draw[edgepaint] ({#1+.60},{#2+.60})--({#1+.23+\dx},{#2+.23+\dy});
  \ifnum#3=1\relax\ifnum#1=2\relax
    \draw[edgepaint] ({#1+.60-3},{#2+.60})--({#1+.23+1-3},{#2+.23});\fi\fi
  \ifnum#3=2\relax\ifnum#2=3\relax
    \draw[edgepaint] ({#1+.60},{#2+.60-4})--({#1+.23},{#2+.23+1-4});\fi\fi}
\newcommand{\honeygraph}{%
  \begin{scope}
  \clip (0,0) rectangle (3,4);
  \foreach \j in {0,1,2}{\foreach \k in {0,1,2,3}{\foreach \dir in {0,1,2}{
    \tikzset{edgepaint/.style={wire!72,line width=.38pt}}
    \drawsiteedge{\j}{\k}{\dir}}}}
  \tikzset{edgepaint/.style={colA,line width=1.40pt,dash pattern=on 2.2pt off .9pt,line cap=round}}
  \foreach \k in {0,1,2,3}{
    \drawsiteedge{0}{\k}{2}
    \drawsiteedge{1}{\k}{0}
    \drawsiteedge{2}{\k}{0}}
  \tikzset{edgepaint/.style={colB,line width=1.65pt,line cap=round}}
  \foreach \k/\a/\b/\c in {0/0/1/2,1/1/2/1,2/0/1/2,3/1/2/1}{
    \drawsiteedge{0}{\k}{\a}
    \drawsiteedge{1}{\k}{\b}
    \drawsiteedge{2}{\k}{\c}}
  \foreach \j in {0,1,2}{\foreach \k in {0,1,2,3}{
    \fill[ink] ({\j+.6},{\k+.6}) circle[radius=1.33pt];
    \filldraw[draw=ink,fill=white,line width=.46pt] ({\j+.23},{\k+.23}) circle[radius=1.33pt];}}
  \end{scope}
  \draw[lightink,dash pattern=on 2pt off 2pt,line width=.42pt] (0,0) rectangle (3,4);}
\newcommand{\heighttriangle}{%
  \fill[colA!5] (0,0)--(4,0)--(0,3)--cycle;
  \foreach \k in {0,1,2,3}{\draw[wire!65,line width=.36pt] (0,\k)--({4-4*\k/3},\k);}
  \foreach \j in {0,1,2,3,4}{\draw[wire!65,line width=.36pt] (\j,0)--(\j,{3-.75*\j});}
  \draw[ink,thin] (0,0)--(4,0)--(0,3)--cycle;
  \draw[colC,densely dashed,thick] (1,-.08)--(1,2.55)
    node[above,font=\small] {$\ell'$};
  \draw[violet,thick] (-.37,1)--(3.83,1) node[right,font=\small] {$\ell$};
  \foreach \j/\k in {0/0,1/0,2/0,3/0,4/0,0/1,1/1,2/1,0/2,1/2,0/3}
     \fill[ink] (\j,\k) circle[radius=1.8pt];
  \foreach \j/\c in {0/3,1/48,2/30}
     \node[above=2pt,fill=white,inner sep=1.0pt,font=\small,text=violet] at (\j,1) {$\c$};
  \draw[colA,line width=1.1pt,dash pattern=on 2pt off .75pt] (0,1) circle[radius=4.0pt];
  \draw[colB,line width=1.3pt] (2,1) circle[radius=4.0pt];
  \foreach \j in {0,1,2,3,4}\node[below=2pt,font=\scriptsize] at (\j,0) {$\j$};
  \foreach \k in {1,2,3}\node[left=3pt,font=\scriptsize] at (0,\k) {$\k$};}
\newcommand{\doubletorus}{%
  \draw[lightink,dash pattern=on 2pt off 2pt] (0,0) rectangle (3.2,1.8);
  \foreach \k in {.50,1.30}{
    \draw[colB,line width=1.9pt] (0,\k)--(.4,\k) (2.8,\k)--(3.2,\k);
    \draw[colA,line width=1.9pt] (.4,\k)--(1.2,\k) (2,\k)--(2.8,\k);
    \draw[colB,line width=1.9pt] (1.2,\k)--(2,\k);
    \foreach \j in {.4,2}\fill[ink] (\j,\k) circle[radius=2.15pt];
    \foreach \j in {1.2,2.8}\filldraw[fill=white,draw=ink,line width=.55pt] (\j,\k) circle[radius=2.15pt];}}
\newcommand{\profileline}[1]{%
  \draw[wire,thick] (-.54,0)--(2.57,0);
  \ifnum#1=0\relax
    \draw[violet,thick] (-.54,0)--(2.5,0) node[right,font=\small] {$\ell$};
  \else
    \draw[violet,thick] (1,-.55)--(1,.61) node[above,font=\small] {$\ell$};
  \fi
  \foreach \j/\n in {0/1,1/2,2/1}{
    \fill[ink] (\j,0) circle[radius=2pt];
    \ifnum#1=0\relax\node[above=3pt,font=\small] at (\j,0) {$\n$};
    \else\ifnum\j=1\relax\node[above right=1pt,font=\small] at (\j,0) {$\n$};\fi\fi
    \node[below=3pt,font=\scriptsize,fill=white,inner sep=1pt] at (\j,-.04) {$(\j,0)$};}}
\newcommand{\strandtoken}[4]{\node[circle,fill=col#3,text=white,font=\sffamily\bfseries\scriptsize,
     inner sep=0pt,minimum size=12.5pt] at (#1,#2) {#4};}
\begin{document}
\title{Toric dimers and Schur positivity}
\author{Pavlo Pylyavskyy}
\date{}
\makeatletter
\begin{center}
{\LARGE\bfseries \@title\par}\vspace{.5em}
{\large \@author\par}
\end{center}
\makeatother
\begin{abstract}
The perfect matchings of a bipartite graph on a torus are graded by two winding numbers. We prove that along every lattice line in the Newton polygon, the sums of matching weights form a P\'olya frequency sequence coefficientwise in the edge variables: every minor of the associated Toeplitz matrix has nonnegative coefficients. Equivalently, for each fixed superposition of $r$ matchings, the winding enumerator of the colorings whose matchings all have height on the chosen line is Schur-positive. The proof uses the based ring of a rectangular affine cell
to show Schur positivity of traces of affine Kazhdan--Lusztig
basis elements. We conjecture the stronger $e$-positivity, extending Stembridge's
interval-product conjecture from the annulus to the torus,
and prove it for two colors.
\end{abstract}

\section{A line in the Newton polygon}

A dimer occupies two neighboring sites of a lattice, and a covering of
the lattice by dimers is a \emph{perfect matching} of the corresponding
graph. Dimer coverings appeared in the work of Fowler and
Rushbrooke~\cite{FR} in statistical mechanics. On a rectangular grid,
they are domino tilings, whose enumeration goes back to
Kasteleyn~\cite{Kasteleyn} and Temperley and Fisher~\cite{TF}.
On a torus, the enumeration can be refined by keeping track of how the
dimers wind around the torus.

Let $G$ be a finite bipartite graph embedded in an oriented torus.
Orient all edges from black to white and fix a reference perfect
matching $M_0$. For any perfect matching $M$, the difference $M-M_0$
is a union of oriented alternating cycles. Their total homology class
$h(M)=[M-M_0]\in H_1(T^2;\Z)\simeq\Z^2$ is called the \emph{height}
of $M$. The convex hull of all possible heights is the
\emph{Newton polygon} of $G$. Changing the reference matching
simply translates the polygon.

Consider the honeycomb in Figure~\ref{fig:first}, with opposite sides
identified. As our reference matching, take the one that matches every black
vertex to its southwest white neighbor. Let us count the matchings that
cross the upper seam exactly once. There are $3$ such matchings that
do not cross the right seam, $48$ that cross it once, and $30$ that
cross it twice. Thus, reading the numbers of matchings along one row
of the Newton polygon, we obtain the polynomial
$3+48t+30t^2$.
Note that this polynomial has two negative real roots.

\begin{figure}[htbp]\centering
\begin{tikzpicture}
  \begin{scope}[x=1.10cm,y=1.10cm]\honeygraph\end{scope}
  \begin{scope}[shift={(5.20cm,.45cm)},x=1.10cm,y=1.10cm]\heighttriangle\end{scope}
\end{tikzpicture}
\figcap{The blue and orange matchings have heights $(0,1)$ and
$(2,1)$, respectively. 
The numbers along the purple line give the number of matchings
at each height. The dashed line $\ell'$ selects matchings of
horizontal winding $1$.}\label{fig:first}
\end{figure}

Up to signs, the sums of matching weights at different heights are
the coefficients of the Kasteleyn spectral polynomial. For positive
edge weights, Kenyon, Okounkov, and Sheffield~\cite{KOS} showed that
the corresponding curve is Harnack. More recently, Kornev~\cite[Corollaries~4.2.2 and~4.3.1]{Kornev}
showed that the absolute values of the coefficients of a reduced
real Harnack polynomial along any lattice line form a P\'olya
frequency sequence. In particular, the generating polynomial
of this sequence, starting at the first nonzero coefficient,
has only negative roots. This explains what we observed in
Figure~\ref{fig:first}, and more generally applies to positive
dimer models with a two-dimensional Newton polygon.
Kornev was motivated by the study of the elementary $n$-valued
group law, encoded by the spectral polynomial of the uniform
$n\times n$ honeycomb. Independently,
Nisse~\cite[Conj.~20.2]{Nisse} conjectured real-rootedness of
line polynomials of Harnack curves and proved it for directions
of lattice width at most four~\cite[Thm.~21.6]{Nisse}.

What happens if we keep track of the individual edges rather than
just count matchings? Assign a variable $w_e$ to each edge $e$ and
define the weight of a matching by $\wt(M)=\prod_{e\in M}w_e$.
Let $a_i$ be the sum of the weights of all matchings of height
$(i,1)$ in our honeycomb example. Setting all edge weights to $1$
recovers the numbers $a_0=3$, $a_1=48$, and $a_2=30$.
The P\'olya frequency property says that every minor of the
Toeplitz matrix $(a_{j-i})$, where $a_k=0$ for $k\notin\{0,1,2\}$,
is nonnegative whenever all edge weights are positive.
In particular, $a_1^2-a_0a_2\geq 0$. But does the polynomial
$a_1^2-a_0a_2$ itself have nonnegative coefficients?
In combinatorial terms, given a multiset of edges of our honeycomb,
are there at least as many ways to decompose it into an ordered pair
of matchings both of height $(1,1)$ as into an ordered pair of
matchings of heights $(0,1)$ and $(2,1)$, respectively?

A similar phenomenon occurs on the cylinder, where matchings have
only one winding number. Saldanha and Tomei~\cite{ST} proved
real-rootedness of the flux polynomial for domino tilings of a
quadriculated annulus. For arbitrary bipartite graphs on a cylinder,
the coefficientwise nonnegativity of all Toeplitz minors was
proved in~\cite{cylinder}.

On the torus we have two winding numbers, and we ask whether
coefficientwise nonnegativity of Toeplitz minors holds along
any lattice line in the Newton polygon. The additional difficulty
is that we now impose a restriction on the heights of individual
matchings. Recoloring a superposition of matchings preserves their
total height, but may move the individual heights off the chosen
line. Our main result is that coefficientwise nonnegativity
holds despite this restriction.

Let $\ell$ be a lattice line with primitive direction $v$.
If no matching has height on $\ell$, set $A_\ell(t)=0$.
Otherwise let $h_*$ be the first occupied height on $\ell$ in
the direction of $v$. For each matching with height on $\ell$, write
$h(M)=h_*+n(M)v$. Define the \emph{slice polynomial}
\[
 A_\ell(t)=\sum_{h(M)\in\ell}\wt(M)t^{n(M)}
 =\sum_{j=0}^L a_jt^j.
\]
Thus $a_j$ is the sum of the weights of all matchings of height
$h_*+jv$. As usual, coefficients outside the support of
$A_\ell(t)$ are zero.
We write $\N[\ew]$ for the set of polynomials in the edge
variables with nonnegative integer coefficients.

\begin{thm}\label{thm:pf}
Let $G$ be a bipartite graph on a torus and $\ell$ any lattice line.
Then every finite minor of the Toeplitz matrix
$(a_{j-i})_{i,j\in\Z}$ is a polynomial in the edge variables
with nonnegative integer coefficients. Equivalently, for every
$r\geq 1$, the symmetric polynomial
\[
 \prod_{i=1}^r A_\ell(x_i)
\]
has a Schur expansion with coefficients in $\N[\ew]$.
\end{thm}

By the Aissen--Schoenberg--Whitney theorem~\cite{ASW}, every nonzero
slice polynomial therefore has only negative real roots at positive edge weights. This deduction is independent of the Harnack
property and applies also when the Newton polygon is a segment or a point.

\paragraph{Coloring a fixed multiset of edges.}
Return to the blue and orange matchings in Figure~\ref{fig:first}.
Forget the colors, keeping only the multiset of edges. To recover
an ordered pair of matchings we can switch the colors independently
on the two alternating cycles. Each switch transfers one unit of
horizontal winding from orange to blue. Thus the four colorings
give the blue and orange matchings horizontal windings
$(0,2)$, $(1,1)$, $(1,1)$, and $(2,0)$. In each coloring both matchings have vertical
height $1$. Recording the two windings in $x_1,x_2$ gives
\[
 x_2^2+2x_1x_2+x_1^2=(x_1+x_2)^2.
\]
In particular, the edge monomial corresponding to this multiset
has coefficient $2-1=1$ in the minor $a_1^2-a_0a_2$.
Now take the vertical line $\ell'$ through $(1,1)$ in the same
figure, reading upwards from $(1,0)$. Of the four colorings, only the two in which both matchings
have height $(1,1)$ are allowed. Recording their vertical
windings in $x_1,x_2$ gives $2x_1x_2$.

More generally, let $\mm=(m_e)$ record the edge multiplicities
in a superposition of $r$ perfect matchings. As in the cylinder
case~\cite{cylinder}, we consider all decompositions of this
multiset of edges into an ordered tuple of perfect matchings,
regarding copies of the same edge as indistinguishable.
On the torus we impose an additional condition: the height
of each matching must lie on a chosen lattice line $\ell$.
Define the \emph{winding polynomial}
\begin{equation}\label{eq:super}
 F_{\mm,\ell}(x_1,\ldots,x_r)
 =\sum_{\substack{M_1\uplus\cdots\uplus M_r=\mm\\
                    h(M_i)\in\ell\ \text{for all }i}}
       x_1^{n(M_1)}\cdots x_r^{n(M_r)} .
\end{equation}
Permuting the matchings shows that $F_{\mm,\ell}$ is symmetric.
Grouping the terms of $\prod_{i=1}^r A_\ell(x_i)$ by their
edge multiplicities, we obtain
\[
 \prod_{i=1}^r A_\ell(x_i)
 =\sum_{\mm}\ew^{\mm}F_{\mm,\ell}(x_1,\ldots,x_r),
 \qquad \ew^{\mm}=\prod_e w_e^{m_e}.
\]
Thus Theorem~\ref{thm:pf} is equivalent to the following.

\begin{thm}\label{thm:winding}
For every superposition $\mm$ of $r$ perfect matchings of $G$
and every lattice line $\ell$, the winding polynomial
$F_{\mm,\ell}$ is Schur-positive.
\end{thm}

In other words, $F_{\mm,\ell}$ is the character of a polynomial
representation of $GL_r$. Superpositions of matchings also
appear in the web models of Fraser, Lam, and Le~\cite{FLL}
and Douglas, Kenyon, and Shi~\cite{DKS}.

\paragraph{A cube on the torus.}
Let us illustrate Theorem~\ref{thm:winding} with the cube
embedded in the torus as in Figure~\ref{fig:cube}.
Consider the superposition in which every edge of the cube
occurs once. The two horizontal rows are $4$-cycles, joined
by four rungs. The two inner rungs join the rows directly,
while the two outer ones cross the horizontal seam.
Choose the blue matching in the first panel as our reference
matching and let $\ell$ be the line of vertical height zero.

\begin{figure}[htbp]\centering
\newcommand{\cuberow}[5]{%
  \draw[col#2] (0,#1)--(1,#1);
  \draw[col#3] (1,#1)--(2,#1);
  \draw[col#4] (2,#1)--(3,#1);
  \draw[col#5] (-.5,#1)--(0,#1) (3,#1)--(3.5,#1);}
\newcommand{\cuberungs}[4]{%
  \draw[col#1] (0,-.55)--(0,0) (0,1)--(0,1.55);
  \draw[col#2] (1,0)--(1,1);
  \draw[col#3] (2,0)--(2,1);
  \draw[col#4] (3,-.55)--(3,0) (3,1)--(3,1.55);}
\begin{tikzpicture}[x=.68cm,y=.94cm,line width=1.5pt]
 \begin{scope}[shift={(0.0,0)}]
  \draw[lightink,densely dashed,thin] (-.5,-.55) rectangle (3.5,1.55);
  \cuberow{0}{A}{B}{A}{B}
  \cuberow{1}{A}{B}{A}{B}
  \cuberungs{C}{C}{C}{C}
  \foreach \x/\y in {0/0,2/0,1/1,3/1}
    \fill[ink] (\x,\y) circle[radius=2pt];
  \foreach \x/\y in {1/0,3/0,0/1,2/1}
    \filldraw[draw=ink,fill=white,line width=.6pt] (\x,\y) circle[radius=2pt];
  \node[font=\small] at (1.5,-.84) {$1,1,1$};
 \end{scope}
 \begin{scope}[shift={(4.75,0)}]
  \draw[lightink,densely dashed,thin] (-.5,-.55) rectangle (3.5,1.55);
  \cuberow{0}{A}{B}{A}{B}
  \cuberow{1}{B}{A}{B}{A}
  \cuberungs{C}{C}{C}{C}
  \foreach \x/\y in {0/0,2/0,1/1,3/1}
    \fill[ink] (\x,\y) circle[radius=2pt];
  \foreach \x/\y in {1/0,3/0,0/1,2/1}
    \filldraw[draw=ink,fill=white,line width=.6pt] (\x,\y) circle[radius=2pt];
  \node[font=\small] at (1.5,-.84) {$0,1,2$};
 \end{scope}
 \begin{scope}[shift={(9.5,0)}]
  \draw[lightink,densely dashed,thin] (-.5,-.55) rectangle (3.5,1.55);
  \cuberow{0}{A}{C}{A}{B}
  \cuberow{1}{A}{C}{A}{B}
  \cuberungs{C}{B}{B}{C}
  \foreach \x/\y in {0/0,2/0,1/1,3/1}
    \fill[ink] (\x,\y) circle[radius=2pt];
  \foreach \x/\y in {1/0,3/0,0/1,2/1}
    \filldraw[draw=ink,fill=white,line width=.6pt] (\x,\y) circle[radius=2pt];
  \node[font=\small] at (1.5,-.84) {$1,1,1$};
 \end{scope}
 \begin{scope}[shift={(14.25,0)}]
  \draw[lightink,densely dashed,thin] (-.5,-.55) rectangle (3.5,1.55);
  \cuberow{0}{A}{B}{C}{B}
  \cuberow{1}{A}{B}{C}{B}
  \cuberungs{C}{C}{A}{A}
  \foreach \x/\y in {0/0,2/0,1/1,3/1}
    \fill[ink] (\x,\y) circle[radius=2pt];
  \foreach \x/\y in {1/0,3/0,0/1,2/1}
    \filldraw[draw=ink,fill=white,line width=.6pt] (\x,\y) circle[radius=2pt];
  \node[font=\small] at (1.5,-.84) {off $\ell$};
 \end{scope}
\end{tikzpicture}
\figcap{The four decompositions into three matchings, up to
permuting colors. Labels record heights along $\ell$ starting
at $(-1,0)$. In the last panel the blue and green matchings have
vertical heights $1$ and $-1$, respectively.}
\label{fig:cube}
\end{figure}

Up to permuting colors, there are exactly four decompositions,
shown in Figure~\ref{fig:cube}. In the first panel, any two
colors form two disjoint $4$-cycles. Keeping the third color
fixed and switching the other two on one of their cycles
gives one of the other three panels.

In the second panel the horizontal heights are $-1,0,1$,
corresponding to exponents $0,1,2$ in the winding polynomial.
Permuting the colors gives the six monomials of $m_{21}$.
In the first and third panels all three matchings have height
$(0,0)$, so each contributes $6x_1x_2x_3$. The last panel
contributes nothing: although the total vertical height is
zero, not all three heights lie on $\ell$. Thus
\[
 F_{\mathbf 1,\ell}
 =m_{21}+12m_{111}
 =s_{21}+10s_{111},
\]
where we used $s_{21}=m_{21}+2m_{111}$ and $s_{111}=m_{111}$.

\paragraph{Paths and traces.}
Choose coordinates so that $\ell$ is horizontal.
In Section~\ref{sec:grid} we turn each matching with height on
$\ell$ into a family of $k$ disjoint paths on a cylinder.
The vertical height determines $k$, while the horizontal height
records the winding of the paths. We prove Theorem~\ref{thm:winding}
by following the colors in a superposition of such families.
The signed enumeration of closed families by principal minors of the path
matrix~\cite{LP,ILP} gives a further application to characteristic
polynomials of totally nonnegative loop matrices
(Corollary~\ref{cor:loop}).
See also~\cite{Izosimov} for the connection between toric
networks and dimer spectral polynomials.

The proof in the cylindrical case has two main ingredients.
First, superpositions of matchings are encoded by products of
interval antisymmetrizers. The sign twist turns these into
symmetrizers, whose products expand positively in the
Kazhdan--Lusztig basis at $q=1$. Second,
irreducible characters take nonnegative values on elements of
this basis~\cite{Haiman,Wolfgang,cylinder}.

The first ingredient has a natural analog on the torus.
At each vertex we average over the colors of the incoming paths,
just as in the cylindrical construction~\cite[Proposition~7.7]{cylinder}.
The new feature is that the paths are cyclically ordered.
Crossing a seam rotates the corresponding color word and
introduces winding variables. We are thus led to a representation
of the extended affine symmetric group. Positivity of
multiplication in the KL basis still holds, but what we now
need is Schur positivity of the traces of individual KL
basis elements in this representation.

This is where the rectangular cell of shape $(k^r)$ comes in.
Its based ring is a matrix ring over the representation ring
of $GL_r$~\cite{KP,Xi}. The key step is to identify the character
variables of this $GL_r$ with our $r$ winding variables.
We do this by computing the action of certain affine permutations
corresponding to elementary symmetric functions in the based ring.
The matrix-ring structure then allows us to construct a basis
of our representation in which the Schur coefficients of
the traces are sums of ordinary KL structure constants.
The resulting positivity theorem (Theorem~\ref{thm:kl-trace})
plays the role of irreducible character positivity in the
cylindrical proof.

\paragraph{The affine matrix-ball construction.}
An important ingredient in our proof is the affine analog of
the Robinson--Schensted correspondence developed by Chmutov,
the author, and Yudovina~\cite{CPY}. In subsequent work,
Kim and the author~\cite{KP} used this correspondence to give
an explicit description of Xi's based-ring isomorphism.
In our rectangular cell, affine permutations are indexed
by triples $(T,U,\nu)$, where $T,U$ are tabloids of shape
$(k^r)$ and $\nu$ is a dominant weight of $GL_r$.
The corresponding based-ring element is $E_{TU}s_\nu$.
We use this description throughout the proof of
Theorem~\ref{thm:kl-trace}, in particular using streams
and their altitudes to identify the affine permutations
corresponding to elementary symmetric functions.

\paragraph{A stronger question.}
A symmetric polynomial is \emph{$e$-positive} if its expansion
in products of elementary symmetric polynomials has nonnegative
coefficients. In the cube example we have
$F_{\mathbf 1,\ell}=e_1e_2+9e_3$, since
$e_1e_2=m_{21}+3m_{111}$. In the honeycomb example we obtained
$e_1^2$ and $2e_2$ for the two different lines.
Is the winding polynomial always $e$-positive?

By Theorem~\ref{thm:pf} and the classical characterization of
finite P\'olya frequency sequences~\cite{ASW}, for any choice of positive
edge weights every nonzero slice polynomial factors as
$A_\ell(t)=a_0\prod_j(1+\rho_jt)$ with $\rho_j>0$. Thus
\[
 \prod_{i=1}^r A_\ell(x_i)
 =a_0^r\prod_j(1+\rho_j e_1+\rho_j^2 e_2+\cdots+\rho_j^r e_r).
\]
In particular, the product is $e$-positive for any choice of
positive edge weights. We conjecture that this positivity
holds coefficientwise in the edge variables as well.

\begin{conj}[Toric line conjecture]\label{conj:line}
For every superposition $\mm$ of $r$ perfect matchings of $G$
and every lattice line $\ell$, the winding polynomial $F_{\mm,\ell}$
is $e$-positive. Equivalently,
\[
 \prod_{i=1}^r A_\ell(x_i)\in\N[\ew][e_1,\ldots,e_r],
 \qquad e_j=e_j(x_1,\ldots,x_r).
\]
\end{conj}

By the Pieri rule, $e$-positivity implies Schur positivity.
Already for two colors, the conjecture is stronger than
Theorem~\ref{thm:pf}: the coefficient of $e_2$ is
$a_1^2-2a_0a_2$ rather than $a_1^2-a_0a_2$.
In Section~\ref{sec:two} we prove the conjecture for two colors
along any lattice line by switching colors on alternating cycles,
as in Figures~\ref{fig:first} and~\ref{fig:two}.

For graphs on an annulus, all heights lie on a single line.
In this case the conjecture for $r$ colors is equivalent to
Stembridge's interval-product conjecture~\cite{Stembridge} on monomial immanants
for partitions with at most $r$ columns~\cite[Theorem~1.5]{cylinder}.
The conjecture on an annulus holds for $r\leq 4$ by the
four-column theorem of the author~\cite[Theorem~1.6]{cylinder}.

\paragraph{Acknowledgments.} This work was supported by Simons
Foundation International grant SFIMPS-TSM-00013120, administered
by the Simons Foundation.

\paragraph{Use of AI.}
The author used ChatGPT (OpenAI) and Claude (Anthropic)
in developing the proofs and writing the paper.

\papersection{From a matching to a closed family of paths}\label{sec:grid}

Choose an integral basis of $H_1(T^2;\Z)$ whose first vector is the
primitive direction of $\ell$. In these coordinates $\ell$ is horizontal.
We replace $G$ by a square grid aligned with these axes, preserving
matching weights and differences of heights. Choosing the coordinates
before drawing the grid lets us use the same argument for every lattice
direction.

\begin{lem}[Grid completion]\label{lem:grid}
Let $G$ be a bipartite graph on the torus with a perfect matching.
In the coordinates chosen above, there is a toroidal grid
$K=C_{2p}\times C_{2q}$ with $p,q\ge2$ and a specialization of its
edge weights to $0$, $1$, and the edge variables of $G$ such that
the matchings of nonzero weight in $K$ are in weight-preserving
bijection with the matchings of $G$. The bijection preserves
differences of heights.
\end{lem}

\begin{proof}
Replacing an edge by a path of odd length does not change the perfect
matchings. Indeed, there are exactly two ways to match the internal
vertices: use the odd edges of the path, covering both endpoints, or use
the even edges, leaving the endpoints free. Put the original edge weight
on one of the odd edges and give all other edges weight $1$. We will
embed such a subdivision of $G$ into the grid, then match the remaining
vertices using edges that are forced in every surviving perfect matching.

First, we make all vertex degrees at most three. Fix a perfect matching
$M$ of $G$. At a vertex $v$ of degree $d\ge4$, replace $v$ by a short
path $v'-v_0-v''$, where $v'$ and $v''$ have the same color as $v$.
Attach two consecutive edges of $v$ to $v'$ and the remaining $d-2$ to
$v''$. Every perfect matching uses exactly one of the original incident
edges, while $v_0$ is matched to the other end of the new path. Thus
perfect matchings are preserved. Give the two new edges weight $1$, and
repeat until all degrees are at most three, carrying $M$ along.

Next we draw the resulting graph on a sufficiently fine rectangular mesh
on the torus, in two stages: first short germs of the edges at each
vertex, then paths joining the germs. Each mesh point will later become a
$2\times2$ block colored as in Figure~\ref{fig:grid-blocks}. At each
vertex $v$, choose either corner of the color of $v$; both choices work.
The edges outside $M$ leave directly through the two sides meeting at
this corner. The edge of $M$ first takes one step to an adjacent corner,
then leaves through the side there not meeting $v$. These exits can
follow the cyclic order of the edges around $v$, since the two edges
outside $M$ may use their two sides in either order. Unused exits are
left empty. Different choices only rotate the germs at $v$ inside a small
disk, so they do not change the drawing up to isotopy.

After refining the mesh, we join the germs by disjoint
horizontal-vertical paths, turning as often as needed. Since we draw on
the torus itself, this works across both periodic seams. The drawing is
isotopic to the original embedding, so every cycle keeps its homology
class. The choices at the two endpoints of an edge are independent; the
paths adapt to them.

Now replace every mesh point by a $2\times2$ block, as in
Figure~\ref{fig:grid-blocks}. At an original vertex $v$, place $v$ at the
corner chosen above, and add the internal step for the edge of $M$. Match
the two remaining corners by a forced domino.

We still need to connect these vertex blocks along the paths drawn on
the mesh. Follow an original edge $e$ from its black endpoint to its
white endpoint. Where its route passes from one block to the next, two
grid edges cross their common side; in the direction of travel, one
leaves a black vertex and the other a white vertex. Choose the one
leaving black if $e\notin M$, and the one leaving white if $e\in M$. In
every intermediate block, the path then enters and leaves at corners of
opposite colors, which are necessarily adjacent. Join these corners by
an internal edge, and match the other two corners by a forced domino.
Tile every unused block by two forced dominoes.

\begin{figure}[htbp]\centering
\begin{tikzpicture}[x=1.05cm,y=1.0cm,
  base/.style={black!23,line width=.65pt},
  bv/.style={circle,fill=ink,draw=ink,inner sep=1.7pt},
  wv/.style={circle,fill=white,draw=ink,inner sep=1.7pt},
  path edge/.style={colB,line width=1.3pt},
  marked/.style={colA,line width=1.5pt},
  forced/.style={black!42,line width=1.4pt},
  meshpt/.style={circle,fill=ink,inner sep=1.3pt},
  downarrow/.style={->,black!55,line width=.9pt}]
\begin{scope}
  \begin{scope}[shift={(0,3.05)}]
    \node[meshpt,label={[font=\small]above left:$v$}] at (0,.5) {};
    \draw[path edge] (0,.5)--(0,1.15);
    \draw[path edge] (0,.5)--(-.55,.5);
    \draw[marked] (0,.5)--(.55,.5) node[right,font=\small] {edge in $M$};
  \end{scope}
  \draw[downarrow] (0,2.40)--(0,1.95);
  \begin{scope}[shift={(-.5,-.1)}]
    \draw[base,dashed,rounded corners=2pt] (-.3,-.3) rectangle (1.3,1.3);
    \draw[base,black!12] (0,0) rectangle (1,1);
    \draw[path edge] (-.66,1)--(0,1)--(0,1.66);
    \draw[marked] (0,1)--(1.66,1);
    \draw[forced] (0,0)--(1,0);
    \node[wv,label={[font=\small]below right:$v$}] at (0,1) {};
    \node[bv] at (1,1) {};
    \node[bv] at (0,0) {}; \node[wv] at (1,0) {};
  \end{scope}
  \node[font=\small] at (0,-.75) {vertex};
\end{scope}
\begin{scope}[shift={(4.3,0)}]
  \begin{scope}[shift={(0,3.05)}]
    \node[meshpt] at (0,.5) {};
    \draw[path edge] (-.55,.5)--(0,.5)--(0,1.15);
  \end{scope}
  \draw[downarrow] (0,2.40)--(0,1.95);
  \begin{scope}[shift={(-.5,-.1)}]
    \draw[base,dashed,rounded corners=2pt] (-.3,-.3) rectangle (1.3,1.3);
    \draw[base,black!12] (0,0) rectangle (1,1);
    \draw[path edge] (-.66,0)--(0,0)--(0,1.66);
    \draw[forced] (1,0)--(1,1);
    \node[wv] at (0,1) {}; \node[bv] at (1,1) {};
    \node[bv] at (0,0) {}; \node[wv] at (1,0) {};
  \end{scope}
  \node[font=\small] at (0,-.75) {path};
\end{scope}
\begin{scope}[shift={(7.9,0)}]
  \begin{scope}[shift={(0,3.05)}]
    \node[meshpt] at (0,.5) {};
  \end{scope}
  \draw[downarrow] (0,2.40)--(0,1.95);
  \begin{scope}[shift={(-.5,-.1)}]
    \draw[base,dashed,rounded corners=2pt] (-.3,-.3) rectangle (1.3,1.3);
    \draw[base,black!12] (0,0) rectangle (1,1);
    \draw[forced] (0,0)--(1,0) (0,1)--(1,1);
    \node[wv] at (0,1) {}; \node[bv] at (1,1) {};
    \node[bv] at (0,0) {}; \node[wv] at (1,0) {};
  \end{scope}
  \node[font=\small] at (0,-.75) {unused};
\end{scope}
\end{tikzpicture}
\figcap{The three kinds of mesh points and their expansion into
$2\times2$ blocks. At a vertex, the germs of the edges outside $M$ leave
directly, while the edge in $M$ takes one step inside the block before
leaving. At a point along a path, the path may turn, as shown, or go
straight through. The gray edges are the forced dominoes.}
\label{fig:grid-blocks}
\end{figure}

Why does this work? The crossings fit at both ends: an edge of $M$
takes an internal step at each endpoint, and its crossings leave white,
so they meet the corners reached by those steps; an edge outside $M$
takes no internal step, and its crossings leave black, so they meet the
vertices themselves. In particular, the corner where a path arrives is
determined by the side it enters through and by whether $e\in M$, so the
two endpoints need no coordination. If the route of $e$ passes through
$b$ intermediate blocks, the resulting path has $b+1$ crossing edges and
$b$ internal edges, together with two additional steps at its endpoints
if $e\in M$. Its length is therefore $2b+1$ or $2b+3$, in either case odd.

Put the original weight of $e$ on one odd-numbered edge of its path,
give all other edges in the construction weight $1$, and set every
remaining grid edge weight to $0$. The forced dominoes are now forced.
Along each path, we can either match its odd-numbered edges,
corresponding to using $e$, or its even-numbered edges, corresponding to
omitting $e$. Thus the surviving perfect matchings are in
weight-preserving bijection with those of $G$.

Finally, the construction only subdivides edges, splits vertices
locally, and moves edges by isotopy. Corresponding alternating cycles
therefore have the same homology class, so differences of heights agree
in both coordinates.
\end{proof}

Cheng, Peng, and Srinivasan gave a height-preserving reduction to a
subgraph of a cylindrical grid~\cite[Lemma~3.1]{CPS}. For a planar
version, see Datta, Kulkarni, and Roy~\cite[Lemma~2.9]{DKR}. Here, as
in~\cite[Lemma~7.1]{cylinder}, we complete the subgraph to a full grid by
placing forced edges on the unused vertices, now on the torus.

\paragraph{The all-down matching.}
Write the grid coordinates as $(j,s)$ modulo $(2p,2q)$,
with a vertex black if $j+s$ is even. From now on we use
as our reference matching the all-down matching $D$, which
matches every black vertex to the white vertex immediately
below it.

Orient all edges outside $D$ from black to white and contract
the edges of $D$. Label each contracted vertex by the coordinates
$(j,s)$ of its black endpoint. The three outgoing arrows from
this vertex lead to
\begin{equation}\label{eq:steps}
 (j-1,s+1),\qquad(j+1,s+1),\qquad(j,s+2).
\end{equation}
All three arrows go up, as in Figure~\ref{fig:contract}.

Consider a perfect matching of the grid. At each contracted
vertex, it either uses the corresponding domino of $D$, or
uses one incoming and one outgoing arrow. Thus perfect
matchings of the grid are in bijection with collections of
vertex-disjoint directed cycles in the contracted graph.
The weight of the corresponding matching is the product of
the weights $w_e$ of the arcs used and the weights of the
dominoes of $D$ at all unvisited vertices.

\begin{figure}[htbp]\centering
\begin{tikzpicture}[x=.92cm,y=.92cm,>=Stealth,blackdot/.style={circle,fill=ink,inner sep=1.9pt},whitedot/.style={circle,draw=ink,fill=white,inner sep=1.65pt},act/.style={colA,very thick}]
\begin{scope}
 \draw[colB,line width=3pt] (0,-.42)--(0,.42);
 \foreach \x/\y in {-1/-.42,1/-.42,0/-1.23}{
  \draw[->] (\x,\y)--({.43*\x},{.43*\y-.57*.42});\draw (\x,\y)--(0,-.42);
  \node[blackdot] at (\x,\y) {};}
 \foreach \x/\y in {-1/.42,1/.42,0/1.23}{
  \draw (0,.42)--(\x,\y);\draw[->] (0,.42)--({.63*\x},{.63*\y+.37*.42});
  \node[whitedot] at (\x,\y) {};}
 \node[blackdot] at (0,.42) {};\node[whitedot] at (0,-.42) {};
 \node[right,colB] at (.10,0) {$D$};
 \node[below,font=\small] at (0,-1.35) {a reference domino};
\end{scope}
\begin{scope}[shift={(3.6,0)}]
 \foreach \x in {-1,0,1}{\draw (\x,-1)--(0,0)--(\x,1);}
 \foreach \y in {-1,1}{\draw[wire,dashed] (-1.26,\y)--(1.26,\y);}
 \draw[act,->] (-1,-1)--(0,0)--(.65,.65);\draw[act] (.65,.65)--(1,1);
 \fill[colB] (0,0) circle (2.5pt);
 \node[below,font=\small] at (0,-1.35) {one passage};
\end{scope}
\begin{scope}[shift={(7.65,0)},x=.84cm,y=.6cm]
 \begin{scope}\clip (-1.55,-1.9) rectangle (2.55,1.9);
 \foreach \s in {-4,...,2}{\foreach \j in {-3,...,4}{
 \pgfmathtruncatemacro{\parbit}{mod(\j+\s+12,2)}
 \ifnum\parbit=0
 \draw[ink!74,thin] (\j,\s)--(\j-1,\s+1) (\j,\s)--(\j+1,\s+1) (\j,\s)--(\j,\s+2);
 \fi}}
 \foreach \s in {-2,...,2}{\foreach \j in {-2,...,3}{\pgfmathtruncatemacro{\parbit}{mod(\j+\s+12,2)}\ifnum\parbit=0 \fill[ink] (\j,\s) circle (1.7pt);\fi}}
 \draw[violet,dashed,thick] (-2,.5)--(3,.5);
 \end{scope}
 \node[below,font=\small] at (.5,-2.08) {a horizontal cut};
\end{scope}
\end{tikzpicture}
\figcap{Left to right: contracting a domino, passing through its vertex, and repeating the construction. Between rows the cut meets the network at integral and half-integral horizontal positions.}\label{fig:contract}
\end{figure}

Cut the torus along $s=\tfrac12$ and number the $N=4p$
intersection points with the contracted graph from left to
right, starting at a fixed vertical seam that avoids these
points. Use the same labels on both boundaries of the
resulting cylinder.

Since all arrows go up, a family of cycles becomes a family
of $k$ disjoint paths from the bottom to the top, where $k$
is the number of intersections with the cut. The sets of starting and
ending labels agree, though the paths may permute these labels.
We call a family with this property \emph{closed}. Figure~\ref{fig:whole-grid} shows
an example with $k=1$.

The height of the corresponding matching is $(d,k)$, where
$d$ is the signed number of crossings of the vertical seam,
with crossings to the right counted positively. Indeed, undoing
the contraction of the dominoes of $D$ recovers the oriented
cycles of $M-D$. Since these cycles are closed on the torus,
$d$ is independent of the choice of seam.

\begin{figure}[htbp]\centering
\begin{tikzpicture}[x=.82cm,y=.82cm,>=Stealth,
  reference/.style={line width=1.6pt,colB!75},
  chosen/.style={line width=1.65pt,colA,line cap=round},
  replaced/.style={green!60!black,densely dotted,line width=1.3pt},
  cut/.style={densely dashed,violet,thick}]
  \begin{scope}
    \begin{scope}
      \clip (-.5,-.5) rectangle (3.5,3.5);
      \foreach \j in {0,...,3}{
        \draw[wire!70] (\j,-.5)--(\j,3.5) (-.5,\j)--(3.5,\j);}
      \foreach \j/\s in {2/0,3/1,0/2,1/3}{
        \draw[reference] (\j,\s)--(\j,{\s-1});
        \ifnum\s=0 \draw[reference] (\j,4)--(\j,3);\fi}
      \foreach \j in {0,...,3}{
        \draw[replaced] (\j,\j)--(\j,{\j-1});
        \draw[chosen] (\j,\j)--({\j+1},\j);}
      \draw[replaced] (0,4)--(0,3);
      \draw[chosen] (-1,3)--(0,3);
      \foreach \j in {0,...,3}{\foreach \s in {0,...,3}{
        \pgfmathtruncatemacro{\paritybit}{mod(\j+\s,2)}
        \ifnum\paritybit=0 \fill[ink] (\j,\s) circle (2.1pt);
        \else \filldraw[fill=white,draw=ink] (\j,\s) circle (1.95pt);\fi}}
    \end{scope}
    \draw[lightink,densely dashed] (-.5,-.5) rectangle (3.5,3.5);
    \node[below,font=\small] at (1.5,-.64) {the matching $M$};
  \end{scope}
  \node[font=\small] at (4.8,1.85) {contract $D$};
  \draw[->,ink] (4.08,1.49)--(5.52,1.49);
  \begin{scope}[shift={(6.6,0)}]
    \begin{scope}
      \clip (-.5,-.5) rectangle (3.5,3.5);
      \foreach \j in {-2,...,4}{\foreach \s in {-2,...,4}{
        \pgfmathtruncatemacro{\paritybit}{mod(\j+\s+4,2)}
        \ifnum\paritybit=0
          \draw[wire!78,thin] (\j,\s)--({\j-1},{\s+1})
             (\j,\s)--({\j+1},{\s+1}) (\j,\s)--(\j,{\s+2});
        \fi}}
      \draw[cut] (-.5,.5)--(3.5,.5);
      \foreach \x in {-.5,0,.5,1,1.5,2,2.5,3,3.5}
        \fill[violet!80] (\x,.5) circle (1.25pt);
      \draw[chosen] (-1,-1)--(4,4);
      \foreach \j in {0,1,2}
        \draw[chosen,->] ({\j+.69},{\j+.69})--({\j+.90},{\j+.90});
      \foreach \j in {0,...,3}
        \fill[ink] (\j,\j) circle (2.1pt);
      \foreach \j/\s in {2/0,3/1,0/2,1/3}
        \fill[colB!75] (\j,\s) circle (2.1pt);
      \filldraw[fill=colA,draw=white,line width=.65pt] (.5,.5) circle (3.3pt);
    \end{scope}
    \draw[lightink,densely dashed] (-.5,-.5) rectangle (3.5,3.5);
    \node[below,font=\small] at (1.5,-.64) {one cycle of height $(1,1)$};
  \end{scope}
\end{tikzpicture}
\figcap{A matching on the $4\times4$ toroidal grid and the
corresponding directed cycle. Opposite sides of each box
are identified.}
\label{fig:whole-grid}
\end{figure}

\begin{example}
Consider the matching $M$ in Figure~\ref{fig:whole-grid}.
The orange dominoes belong to both $M$ and $D$, the solid
blue edges to $M$, and the dotted green edges to $D$.
The blue and green edges form an alternating cycle, which
becomes a directed cycle after contracting $D$. The cycle
winds once around the torus in each direction, so $M$ has
height $(1,1)$. The cycle uses just one of the eight points
on the purple cut.
\end{example}

\paragraph{Counting closed families.}
We now weight path families by the product of their arc
weights $w_e$. If an arc is split by the horizontal cut,
assign its weight to just one of the two pieces.

Let $g(t)$ be the path matrix of the resulting cylinder.
Its entry $g_{ij}(t)$ is the sum of the weights of all paths
from boundary point $j$ at the bottom to boundary point $i$
at the top. Each crossing of the vertical seam to the right
contributes an additional factor of $t$, and each crossing
to the left a factor of $t^{-1}$.

The following is a version of the cylindric path-counting
identity of~\cite[Theorem~3.5]{LP}.

\begin{lem}\label{lem:principal-minors}
For $0\leq k\leq N$, put
\[
 B_k(t)=\sum_{|I|=k}\det g_{I,I}(t)
       =[z^k]\det(I_N+zg(t)).
\]
Then $B_k(t)$ is the weighted sum over closed families of $k$
disjoint paths, each counted with the sign of its endpoint
permutation.
\end{lem}

\begin{proof}
Fix a set $I$ of $k$ boundary labels. Expanding
$\det g_{I,I}(t)$ gives a signed sum over families of paths
from $I$ to $I$. As in the usual Lindstr\"om argument,
order the vertices from bottom to top, breaking ties arbitrarily.
At the first vertex shared by two or more paths, take the two
paths with the smallest starting labels and switch their tails.
This preserves the weight of the family, including the seam
factors, and reverses the sign of the endpoint permutation.
Thus the intersecting families cancel in pairs.
Summing over $I$ gives the desired signed enumeration.

The coefficient identity follows by multilinearity of the
determinant: choosing the columns indexed by $I$ from $zg(t)$
and the remaining columns from $I_N$ gives
$z^{|I|}\det g_{I,I}(t)$.
\end{proof}

\begin{example}
Consider the matching on the $4\times4$ toroidal grid in
Figure~\ref{fig:swap}. After contracting $D$, each path
moves three columns to the right and one to the left over
one vertical period. Thus the two paths interchange $A$ and $B$,
with one crossing of the vertical seam.
With all edge weights equal to $1$, this family contributes
$-t$ to $B_2(t)$, since its endpoint permutation is a transposition.
\end{example}

\begin{figure}[htbp]\centering
\begin{tikzpicture}[x=.78cm,y=.70cm,>=Stealth,
  grid edge/.style={wire!75,line width=.43pt},
  boundary/.style={lightink,densely dashed,line width=.48pt},
  domino/.style={ink,line width=2pt,line cap=round},
  strand/.style={line width=1.65pt,line cap=round,line join=round}]
 \begin{scope}
   \begin{scope}
     \clip (-.5,.5) rectangle (3.5,4.5);
     \foreach \j in {0,...,3}{\draw[grid edge] (\j,.5)--(\j,4.5);}
     \foreach \s in {1,...,4}{\draw[grid edge] (-.5,\s)--(3.5,\s);}
     \foreach \s in {2,3,4}{
       \draw[domino] (0,\s)--(1,\s) (2,\s)--(3,\s);}
     \draw[domino] (-1,1)--(0,1) (1,1)--(2,1) (3,1)--(4,1);
     \foreach \s in {1,...,4}{\foreach \j in {0,...,3}{
       \ifodd\numexpr\j+\s\relax
         \filldraw[fill=white,draw=ink,line width=.55pt]
           (\j,\s) circle[radius=2pt];
       \else
         \fill[ink] (\j,\s) circle[radius=2.15pt];
       \fi}}
   \end{scope}
   \draw[boundary] (-.5,.5) rectangle (3.5,4.5);
   \foreach \s/\row in {1/1,2/2,3/3,4/{4\equiv0}}{
     \node[left=2pt,font=\scriptsize] at (-.5,\s) {$s=\row$};}
   \node[font=\small] at (1.5,-.65) {the matching $M$};
 \end{scope}
 \begin{scope}[shift={(5.55,0)}]
   \begin{scope}
     \clip (-.5,.5) rectangle (3.5,4.5);
     \foreach \s in {-1,...,4}{\foreach \j in {-1,...,4}{
       \ifodd\numexpr\j+\s\relax\else
         \draw[grid edge] (\j,\s)--({\j-1},{\s+1})
           (\j,\s)--({\j+1},{\s+1}) (\j,\s)--(\j,{\s+2});
       \fi}}
     \draw[strand,colA] (.5,.5)--(3,3)--(2,4)--(2.5,4.5);
     \draw[strand,colB] (2.5,.5)--(3.5,1.5)
       (-.5,1.5)--(1,3)--(0,4)--(.5,4.5);
     \draw[colA,-{Stealth[length=4.6pt,width=4.3pt]}] (1.41,1.41)--(1.72,1.72);
     \draw[colB,-{Stealth[length=4.6pt,width=4.3pt]}] (2.98,.98)--(3.30,1.30);
     \foreach \s in {1,...,4}{\foreach \j in {0,...,3}{
       \ifodd\numexpr\j+\s\relax\else
         \fill[ink] (\j,\s) circle[radius=1.65pt];
       \fi}}
   \end{scope}
   \draw[boundary] (-.5,.5) rectangle (3.5,4.5);
   \foreach \x/\pointlabel/\bottom/\top in {.5/A/colA/colB,2.5/B/colB/colA}{
     \fill[\bottom] (\x,.5) circle[radius=2.2pt];
     \fill[\top] (\x,4.5) circle[radius=2.2pt];
     \node[below=1pt,font=\small] at (\x,.5) {$\pointlabel$};
     \node[above=1pt,font=\small] at (\x,4.5) {$\pointlabel$};}
   \node[font=\small] at (1.5,-.65) {after contracting $D$};
 \end{scope}
\end{tikzpicture}
\figcap{Blue and orange distinguish the two strands of the same
matching. They interchange $A$ and $B$, forming a single cycle
after gluing.}
\label{fig:swap}
\end{figure}

\paragraph{The sign of a closed family.}
As we follow $k>0$ disjoint paths from bottom to top,
their left-to-right order changes only at seam crossings,
when the first path becomes the last or vice versa.
Each such cyclic shift has sign $(-1)^{k-1}$.
Thus a family of horizontal winding $d$ has endpoint
permutation of sign $(-1)^{(k-1)d}$.
By Lemma~\ref{lem:principal-minors}, we obtain
\begin{equation}\label{eq:closed-path-count}
 B_k((-1)^{k-1}x)
 =\sum_{\mathcal P}\wt(\mathcal P)x^{d(\mathcal P)},
\end{equation}
where the sum is over closed families of $k$ disjoint paths,
$\wt(\mathcal P)$ is the product of their arc weights, and
$d(\mathcal P)$ is their horizontal winding. For $k=0$ both
sides equal $1$. The same argument applies to any directed
network on the torus whose arcs go strictly up. We use
\eqref{eq:closed-path-count} in Corollary~\ref{cor:loop}. The same
seam sign $(-1)^{k-1}$ enters the color-word action below.

\papersection{Schur positivity of a closed path family}\label{sec:affine}

Recall that we want to prove Schur positivity of the winding
polynomial $F_{\mm,\ell}$ of a fixed superposition of $r$ matchings, all
of whose heights lie on the same horizontal line.
By the construction of the previous section, each matching
corresponds to a closed family of $k$ disjoint paths, where
$k$ is the common vertical height. Give the paths of the
$i$th matching color $i$.

For each arc $e$, record the set of colors of the paths
using it. Fixing the superposition fixes the size $m_e$
of this set. At each contracted vertex the incoming color
sets are pairwise disjoint, since paths of the same color
cannot meet. The outgoing arcs partition the same set of
colors into subsets of the prescribed sizes. Each color
not passing through the vertex uses the reference domino.

This description extends naturally to any finite directed
network embedded in the torus with all arcs going strictly up.
Given arc multiplicities $(m_e)$, a \emph{coloring} assigns
to each arc $e$ a subset of $[r]$ of size $m_e$, so that at
each vertex the incoming and outgoing color sets form two
partitions of the same set. Thus each color forms a collection
of vertex-disjoint directed cycles.

We call a symmetric Laurent polynomial \emph{Schur Laurent-positive}
if multiplying it by a sufficiently large power of
$x_1\cdots x_r$ gives a Schur-positive polynomial.
For any weakly decreasing integer vector $\nu$ of length $r$,
we write
\[
 s_\nu(x)=(x_1\cdots x_r)^{\nu_r}
 s_{\nu-(\nu_r^r)}(x).
\]

\begin{thm}[Closed-path trace]\label{lem:trace}
Fix the arc multiplicities in such a network and consider all
colorings in which each color crosses a horizontal cut exactly
$k$ times. Let $\omega_i$ be the horizontal winding of color $i$.
Then the Laurent polynomial
\[
 \sum_{\text{colorings}} x_1^{\omega_1}\cdots x_r^{\omega_r}
\]
is a nonnegative integer linear combination of the $s_\nu(x)$.
\end{thm}

This is the main result of this section. We prove it using
the Kazhdan--Lusztig theory of the extended affine symmetric
group, and then use the grid construction of
Section~\ref{sec:grid} to deduce Theorem~\ref{thm:pf}.

\subsection{Sweeping past a vertex}

Choose a vertical seam away from the vertices and transverse to
the arcs. Move a horizontal cut once around the torus, reading
its intersections with the arcs from left to right, starting at
the seam. Begin at a height containing neither a vertex nor a
seam crossing. By a small
perturbation we can encounter the vertices and the seam
crossings one at a time. Between these events the order of the
arcs is unchanged.

Assume $k\geq1$ and let $n=rk$. We may suppose the total
multiplicity at the cut is $n$ and the incoming and outgoing
totals agree at every vertex, since otherwise there are no
colorings. At each intersection with an arc of multiplicity
$h$, make $h$ consecutive positions, or \emph{slots}, and list
the colors of that arc in any order. This gives a word of length
$n$ in which each color occurs $k$ times.

An element $w$ of the extended affine symmetric group $\widetilde S_n$ is
a bijection of $\Z$ satisfying $w(a+n)=w(a)+n$.
For $1\leq a\leq n$, write
\[
 w(a)=\sigma(a)+n\delta_a,
\]
where $\sigma\in S_n$ and $\delta_a\in\Z$.
In particular, the rotation $\rho(a)=a+1$ moves the last
letter of the word across the seam to the first position.

Let $\mathcal V_x$ be the vector space over
$\mathbb Q(x_1,\ldots,x_r)$ with basis all words in the
alphabet $[r]$ containing exactly $k$ occurrences of each
letter. Each letter records the color of a path.

Define the action of $w\in\widetilde S_n$ on a word as follows.
The letter in position $a$ moves to position $\sigma(a)$,
contributing a factor $((-1)^{k-1}x_i)^{\delta_a}$ if the
letter is $i$. In addition, we include a factor of $-1$
for every pair of occurrences of the same letter whose
relative order is reversed by $\sigma$. For example,
the transposition $(1,3)$ sends the word $1212$ to $-1212$.
Both the signs and the winding factors multiply under
composition, so this defines a representation of
$\widetilde S_n$.

We now account for the fact that the colors on an arc
have no preferred order. Fix an occupation vector
$\eta=(\eta_1,\ldots,\eta_b)$ listing the multiplicities of
the arcs in their order at the cut. Divide the positions of a
word into consecutive blocks of sizes $\eta_1,\ldots,\eta_b$.
Let $P_\eta$ be the subgroup of $S_n$ that permutes positions
within each block, and set
\[
 p_\eta=\frac{1}{|P_\eta|}\sum_{\sigma\in P_\eta}\sigma.
\]
If a block contains two occurrences of the same letter,
the transposition exchanging them fixes the word but
contributes a sign of $-1$. Thus averaging over $P_\eta$
gives zero. Otherwise, all orders of the letters within
the blocks give the same average. These averages form a basis of the image
$p_\eta\mathcal V_x$ of the projection $p_\eta$.
The basis vectors are thus indexed by the possible sets
of colors on these arcs.

\paragraph{A vertex.}
Just below a vertex $v$, the incoming arcs are consecutive
along the cut, since they all converge to $v$.
Let $J$ be the interval of their $m$ slots.
Just above $v$, the outgoing arcs occupy the same interval.
Let $b_1,\ldots,b_d$ be their multiplicities, in order,
and let $p_J$ be the average over all permutations of $J$.

Write $\eta$ and $\eta'$ for the occupation vectors just below
and just above $v$, respectively. We want an operator
$T_v:p_\eta\mathcal V_x\to p_{\eta'}\mathcal V_x$ that sends
each basis vector to the sum of all basis vectors obtained
by distributing its incoming colors among the outgoing arcs
in an allowed way. We claim that
\begin{equation}\label{eq:vertex-operator}
 T_v=\binom{m}{b_1,\ldots,b_d}\,p_J .
\end{equation}

Indeed, the average $p_J$ absorbs the averages within the
incoming arcs and leaves the other blocks unchanged.
If some color occurs twice in $J$, the transposition of
its two occurrences acts by $-1$, so the average vanishes.
Otherwise, permuting the slots in $J$ does not change the
relative order of the copies of any color in the full word.
Thus all $m!$ permutations contribute with positive sign.

Each distribution of the incoming colors among the outgoing
arcs corresponds to exactly $b_1!\cdots b_d!$ of these
permutations. Averaging over them gives the basis vector
for that distribution. The multinomial factor
in~\eqref{eq:vertex-operator} therefore makes each allowed
distribution appear with coefficient $1$. If $m=0$, then
$T_v$ is the identity.

\begin{example}
Figure~\ref{fig:vertex-average} shows a vertex with two
incoming arcs carrying color sets $\{1,2\}$ and $\{3\}$,
and two outgoing arcs of multiplicities $1$ and $2$.
Here $m=3$ and $(b_1,b_2)=(1,2)$, so $T_v=3p_J$.
Each choice of the color on the first outgoing arc occurs twice
among the six permutations of the incoming slots. Thus
\[
T_v(\{1,2\}\mid\{3\})
=
\{1\}\mid\{2,3\}
+\{2\}\mid\{1,3\}
+\{3\}\mid\{1,2\}.
\]
With incoming sets $\{1,2\}$ and $\{2\}$, the repeated color
gives $T_v(\{1,2\}\mid\{2\})=0$.
\end{example}

\begin{figure}[htbp]\centering
\begin{tikzpicture}[x=.9cm,y=.72cm,>=Stealth,
  arc/.style={ink!75,semithick}, cut/.style={wire,densely dashed},
  box/.style={rounded corners=2pt,draw=wire,fill=wire!9}]
 \begin{scope}
   \draw[cut] (-1.36,-.92)--(1.36,-.92)
              (-1.36,.92)--(1.36,.92);
   \draw[wire!65,thin] (0,-.92)--(0,.92);
   \draw[arc] (-1,-.92)--(0,0)--(-1,.92)
              (1,-.92)--(0,0)--(1,.92);
   \draw[ink!75,-{Stealth[length=3.6pt]}] (-.77,-.7084)--(-.45,-.414);
   \fill[ink] (0,0) circle[radius=2.2pt];
   \node[right=2pt,font=\small] at (0,0) {$v$};
   \node[below,font=\small] at (-1,-.92) {$\{1,2\}$};
   \node[below,font=\small] at (1,-.92) {$\{3\}$};
   \node[above,font=\small] at (-1,.92) {one color};
   \node[above,font=\small] at (1,.92) {two colors};
 \end{scope}
 \begin{scope}[shift={(4.7,0)}]
   \foreach \y/\a/\ca/\b/\cb/\c/\cc in
     {.90/1/A/2/B/3/C,0/2/B/1/A/3/C,-.90/3/C/1/A/2/B}{
     \draw[box] (-.35,{\y-.35}) rectangle (.35,{\y+.35});
     \draw[box] (.62,{\y-.35}) rectangle (2.04,{\y+.35});
     \strandtoken{0}{\y}{\ca}{$\a$}
     \strandtoken{1.01}{\y}{\cb}{$\b$}
     \strandtoken{1.65}{\y}{\cc}{$\c$}}
 \end{scope}
\end{tikzpicture}
\figcap{A vertex with incoming color sets $\{1,2\}$ and $\{3\}$,
and outgoing multiplicities $1$ and $2$.}
\label{fig:vertex-average}
\end{figure}

\paragraph{A seam crossing.}
Suppose an arc of multiplicity $h$ crosses the seam from
left to right. Its $h$ slots move from the end of the word
to the beginning, preserving their order. This is precisely
the action of $\rho^h$.
For each color $i$ on the arc, its moving copy passes the
other $k-1$ copies of the same color. The resulting sign
$(-1)^{k-1}$ cancels the sign in the winding factor
$(-1)^{k-1}x_i$. Thus the contribution is simply the product
of the $x_i$ over the colors on the arc.

A crossing in the opposite direction is represented by
$\rho^{-h}$ and contributes the product of the corresponding
$x_i^{-1}$. In both cases the rotation preserves the order
of slots within each arc and hence takes block averages
to block averages.

\begin{proof}[Proof of Theorem~\ref{lem:trace}]
For $k=0$, there is exactly one coloring if all arc
multiplicities are zero, and none otherwise. Assume $k\geq1$.
Let $\eta_0$ be the multiplicities at the initial cut, and let
$U_1,\ldots,U_s$ be the vertex operators and rotations encountered
as we sweep once around the torus. The product $U_s\cdots U_1$
maps $p_{\eta_0}\mathcal V_x$ to itself. Taking its trace
in the color-set basis requires that the color sets at the
final cut agree with those at the initial cut. Thus
\begin{equation}\label{eq:sweep-trace}
 \sum_{\text{colorings}}\prod_{i=1}^r x_i^{\omega_i}
 =\operatorname{tr}_{\mathcal V_x}
       \bigl(U_s\cdots U_1\,p_{\eta_0}\bigr).
\end{equation}
The projection $p_{\eta_0}$ on the right allows us to take
the trace on the full space $\mathcal V_x$, since the operator
vanishes on $\ker p_{\eta_0}$.

We use the Kazhdan--Lusztig (KL) basis $C_w$ of the extended
affine Hecke algebra, with the conventions
$(T_s-q)(T_s+q^{-1})=0$, $C_s=T_s+q^{-1}$ for a simple
reflection, and $C_{\rho^h}=T_{\rho^h}$ for a rotation.
Write $C_w(1)$ for the specialization at $q=1$.
Recall that for a finite standard parabolic subgroup $W_I$
with longest element $d_I$,
\[
 C_{d_I}(1)=\sum_{w\in W_I}w.
\]
Thus the projection $p_{\eta_0}$ and all the vertex operators
$T_v$ are positive rational multiples of KL basis elements.
The rotations $\rho^h$ are themselves KL basis elements,
since they have length zero.

By positivity of multiplication in the KL basis~\cite{EW},
the product $U_s\cdots U_1p_{\eta_0}$ is a nonnegative
rational linear combination of the $C_w(1)$.
Here we use the fact that multiplication by length-zero
elements permutes the KL basis, so positivity extends
to the extended affine group.

It remains to show that the trace of each $C_w(1)$ on
$\mathcal V_x$ is Schur Laurent-positive. This is precisely
the content of Theorem~\ref{thm:kl-trace} below.
Together with~\eqref{eq:sweep-trace}, it gives the desired
positivity. The coefficients in the Schur Laurent expansion
are integers, since the coloring enumerator has integer
coefficients and the $s_\nu(x)$ form an integral basis of
symmetric Laurent polynomials.
\end{proof}

\begin{example}
Take $r=k=2$. The six basis words of $\mathcal V_x$ are
$1122$, $1212$, $1221$, $2112$, $2121$, and $2211$.
Let $s_0$ be the affine simple reflection exchanging the
first and last slots across the seam, as shown in
Figure~\ref{fig:affine-word-trace}. Consider $w=s_0s_2s_1s_3$.
Since each simple reflection occurs only once, we have
\[
 C_w(1)=(1+s_0)(1+s_2)(1+s_1)(1+s_3).
\]

The product $(1+s_1)(1+s_3)$ kills $1122$ and $2211$
and sends each of the other four words to
\[
 u=1212+1221+2112+2121.
\]
The factor $1+s_2$ kills the middle two terms in $u$.
The action on the remaining terms is illustrated on the
right of Figure~\ref{fig:affine-word-trace}.
The factors $x_1/x_2$ and $x_2/x_1$ arise when the two
colors cross the seam in opposite directions. We obtain
\[
\begin{aligned}
 (1+s_0)(1+s_2)u
 &=\left(1+\frac{x_1}{x_2}\right)(1212+1122)\\
 &\quad+\left(1+\frac{x_2}{x_1}\right)(2121+2211).
\end{aligned}
\]
Of the four words with this image, only $1212$ and $2121$
appear in the image itself. These are the two boxed words
in the figure. Thus
\[
 \operatorname{tr}_{\mathcal V_x}C_w(1)
 =2+\frac{x_1}{x_2}+\frac{x_2}{x_1}
 =s_{(1,-1)}(x)+s_{(0,0)}(x).
\]
\end{example}

\begin{figure}[htbp]
\centering
\begin{tikzpicture}[x=1cm,y=1cm,>=Stealth,
  slot/.style={circle,draw=lightink,fill=white,inner sep=0pt,
               minimum size=15pt,font=\small},
  swap/.style={draw=lightink,semithick},
  winding/.style={draw=violet,semithick,-{Stealth[length=3.5pt]}},
  panel/.style={font=\small\bfseries,text=ink}]
  \begin{scope}
    \node[panel] at (0,1.72) {};
    \coordinate (p1) at (-.85,.84);
    \coordinate (p2) at ( .85,.84);
    \coordinate (p3) at ( .85,-.84);
    \coordinate (p4) at (-.85,-.84);
    \draw[swap] (p1)--node[above=2pt] {$s_1$} (p2);
    \draw[swap] (p4)--node[below=2pt] {$s_3$} (p3);
    \draw[swap] (p2)--node[right=2pt] {$s_2$} (p3);
    \draw[draw=violet,semithick] (p4)--(p1);
    \node[right=2pt,text=violet] at (-.85,.30) {$s_0$};
    \draw[lightink,densely dashed] (-1.50,0)--(-.32,0);
    \node[left=1pt,font=\small,text=lightink] at (-1.50,0) {seam};
    \foreach \i in {1,...,4}{\node[slot] at (p\i) {$\i$};}
  \end{scope}
  \begin{scope}[shift={(6.45,0)}]
    \node[panel] at (0,1.72) {The action of $(1+s_0)(1+s_2)$};
    \foreach \xc/\yc in {-1.75/1.02,1.75/-1.02}{
      \draw[rounded corners=3pt,draw=ink!80,fill=wire!10,semithick]
        ({\xc-1.04},{\yc-.32}) rectangle ({\xc+1.04},{\yc+.32});}
    \foreach \xc/\yc/\a/\b/\c/\d in
      {-1.75/1.02/1/2/1/2,1.75/1.02/1/1/2/2,
       -1.75/-1.02/2/2/1/1,1.75/-1.02/2/1/2/1}{
      \foreach \dx/\digit in {-.72/\a,-.24/\b,.24/\c,.72/\d}{
        \ifnum\digit=1\relax
          \strandtoken{{\xc+\dx}}{\yc}{A}{\digit}
        \else
          \strandtoken{{\xc+\dx}}{\yc}{B}{\digit}
        \fi}}
    \foreach \yy in {-1.02,1.02}{
      \draw[swap,{Stealth[length=3.5pt]}-{Stealth[length=3.5pt]}]
        (-.62,\yy)--node[above=1pt] {$s_2$} (.62,\yy);}
    \foreach \xc in {-1.75,1.75}{
      \draw[winding] ({\xc-.12},.65)--node[left=2pt,text=violet]
        {$\frac{x_2}{x_1}$} ({\xc-.12},-.65);
      \draw[winding] ({\xc+.12},-.65)--node[right=2pt,text=violet]
        {$\frac{x_1}{x_2}$} ({\xc+.12},.65);}
    \node[font=\small,text=violet] at (0,0) {$s_0$};
  \end{scope}
\end{tikzpicture}
\figcap{The four simple reflections on cyclically ordered slots
(left) and the action of $s_0$ and $s_2$ on words (right).
The arrows across the seam carry winding factors.
Only the boxed words contribute to the trace.}
\label{fig:affine-word-trace}
\end{figure}

\subsection{An affine Kazhdan--Lusztig trace}

Recall that the two-sided cells of the extended affine symmetric
group are indexed by partitions $\lambda\vdash n$. By Xi's
theorem, the based ring of the cell of shape $\lambda$ is a
matrix ring over the representation ring of
$\prod_j GL_{m_j}$, where $m_j$ is the multiplicity of the
part $j$ in $\lambda$. In the description of Kim and the
author~\cite{KP,Xi}, the rows and columns of the matrix ring
are indexed by affine Robinson--Schensted tabloids. Under this identification, each basis element $t_w$
corresponds to a matrix $E_{TU}\chi$, where $T$ and $U$
are the insertion and recording tabloids of $w$, respectively,
$E_{TU}$ is the corresponding matrix unit, and $\chi$ is an
irreducible character of $\prod_j GL_{m_j}$.
Thus the elements of a left cell have the same column index.

We are interested in the rectangular cell of shape $(k^r)$,
for which the group above is simply $GL_r$. The key step
in our argument is to identify the character variables of
this $GL_r$ with our winding variables $x_1,\ldots,x_r$.

Let $P=S_r^k$ be the parabolic subgroup permuting the entries
within $k$ consecutive blocks of size $r$, and let $d_P$ be
its longest element. The insertion and recording tabloids
of $d_P$ coincide and are obtained by filling the rectangle
down its columns~\cite[Lemma~3.3]{KP}. Denote this tabloid by $0$.
The left cell containing $d_P$ is the \emph{anti-canonical left cell}.
Its intersection with its inverse is the \emph{anti-canonical corner},
consisting of the elements with both tabloids equal to $0$.

In this rectangular cell we write $w=(T,U,\nu)$ if $t_w$
corresponds to $E_{TU}s_\nu$ under~\cite[Thm.~7.2]{KP}.
Thus $\nu$ is the dominant $GL_r$ weight indexing the character.
In the third position $0$ denotes the zero weight, so $d_P=(0,0,0)$.
We use the same triple to index the ordinary KL basis element $C_w$.

Write $h_{x,y,z}$ for the coefficient of $C_z$ in the
product $C_xC_y$. Recall that the multiplication in the
based ring is given by the coefficients of $q^{a(z)}$
in $h_{x,y,z}$, where $a$ is Lusztig's $a$-function.

\begin{thm}[Affine KL trace]\label{thm:kl-trace}
For every $w\in\widetilde S_n$, the trace of $C_w(1)$ on
$\mathcal V_x$ is Schur Laurent-positive with integer
coefficients. Moreover, for $n\geq3$ we have
\begin{equation}\label{eq:kl-trace}
 [s_\nu]\operatorname{tr}_{\mathcal V_x} C_w(1)
 =\sum_T h_{w,(T,0,0),(T,0,\nu)}(1),
\end{equation}
where the sum is over all tabloids of shape $(k^r)$.
\end{thm}

\begin{example}
Return to the example of Figure~\ref{fig:affine-word-trace},
where $r=k=2$ and $w=s_0s_2s_1s_3=[3,0,5,2]$.
We have six tabloids of shape $(2,2)$, but only one of them
can contribute to~\eqref{eq:kl-trace}. Indeed, every term in
the KL expansion of $C_wC_{(T,0,0)}$ must have left descents
$0$ and $2$. The only tabloid with these descents is
\[
 T=\begin{array}{|c|c|}
 \hline
 2&4\\ \hline
 1&3\\ \hline
 \end{array}.
\]
For this tabloid we have
\[
 (T,0,0)=[3,2,5,4],\qquad
 (T,0,(1,-1))=[5,0,7,2].
\]
One can compute that
\[
 C_{[3,0,5,2]}C_{[3,2,5,4]}
 =C_{[3,2,5,4]}+C_{[5,0,7,2]}.
\]
Thus the right-hand side of~\eqref{eq:kl-trace} is $1$
for $\nu=(0,0)$ and $\nu=(1,-1)$, and zero otherwise.
We recover our earlier computation
\[
 \operatorname{tr}_{\mathcal V_x}C_w(1)
 =s_{(0,0)}(x)+s_{(1,-1)}(x).
\]
\end{example}

The idea of the proof is as follows. Let $p$ be the averaging
operator over the parabolic subgroup $P=S_r^k$. We first
observe that $p\mathcal V_x$ is one-dimensional.
Our main task is to show that $C_{(0,0,\nu)}(1)/|P|$
acts on this line by multiplication by $s_\nu(x)$.
To do this, we identify the affine permutations corresponding
to the elementary symmetric functions in the based ring
and compute their action on color words. This identifies
the character variables with the winding variables.

We then use the matrix-ring structure of the based ring
to extend this calculation from the corner $(0,0)$ to
the entire left cell with recording tabloid $0$.
Starting with a nonzero vector $b\in p\mathcal V_x$,
we construct a basis $b_T=C_{(T,0,0)}(1)b$ of $\mathcal V_x$
in which
\[
 C_{(T,0,\nu)}(1)b=s_\nu(x)b_T.
\]
In this basis, the action of an arbitrary KL element
$C_w(1)$ is described by ordinary KL structure constants.
Taking the trace gives~\eqref{eq:kl-trace}, and Schur
Laurent positivity follows from KL positivity.
The cases $n=1,2$ are treated separately at the end.

Chapelier-Laget, Guilhot, Little, and Parkinson~\cite{CGLP}
developed a theory of induced representations associated with
affine two-sided cells, including a relative Satake isomorphism
and a description of the action of KL elements in the
anti-canonical corner in terms of Schur functions
\cite[Thms.~3.12 and~7.4]{CGLP}.
Here we give an independent argument for the rectangular
case at $q=1$, directly identifying the character variables
with our winding variables.

For a finite standard parabolic subgroup $H$ with longest
element $d_H$, put
\[
 \pi_H=\sum_{g\in H}q^{2\ell(g)-\ell(d_H)}.
\]
Recall that $C_{d_H}^2=\pi_H C_{d_H}$.
For $H=W_I$ we write $d_I$ and $\pi_I$.

\begin{lem}[Multiplication through a parabolic]\label{lem:parabolic-cell}
Let $\mathfrak c$ be a two-sided cell and let $d_I$ be the
longest element of the parabolic subgroup whose block sizes
are the column lengths of the shape of $\mathfrak c$.
Suppose $x,y\in\mathfrak c$ satisfy $x\sim_L d_I$
and $y\sim_R d_I$.
Then every structure constant $h_{x,y,z}$ is divisible
by $\pi_I$ in $\Z[q,q^{-1}]$. Moreover, for $z\in\mathfrak c$,
the quotient $h_{x,y,z}/\pi_I$ equals the coefficient of
$t_z$ in the based-ring product $t_xt_y$.
\end{lem}

\begin{proof}
Since $x\sim_L d_I$ and $y\sim_R d_I$, the right descents
of $x$ and the left descents of $y$ contain $I$.
It follows that
\[
 C_x=A C_{d_I},\qquad C_y=C_{d_I}B
\]
for some $A,B$ in the Hecke algebra over $\Z[q,q^{-1}]$.
Indeed, write $C_x=\sum_u c_uT_u$. Since $C_xT_s=qC_x$
for every $s\in I$, the Hecke multiplication rule gives
$c_{us}=qc_u$ whenever $s\in I$ and $us>u$.
Thus, if $a$ is the shortest representative of a coset
$aW_I$, then $c_{av}=q^{\ell(v)}c_a$ for every $v\in W_I$.
The contribution of this coset to $C_x$ is therefore
\[
 c_a\sum_{v\in W_I}q^{\ell(v)}T_{av}
 =c_aq^{\ell(d_I)}T_aC_{d_I}.
\]
Summing over the cosets gives $C_x=AC_{d_I}$ with $A$
in the Hecke algebra over $\Z[q,q^{-1}]$.
The factorization of $C_y$ follows in the same way.

Using $C_{d_I}^2=\pi_I C_{d_I}$, we obtain
\[
 C_xC_y=\pi_I A C_{d_I}B,
\]
which proves the divisibility assertion.

Now take $z\in\mathfrak c$. Since
\[
 a(z)=a(d_I)=\ell(d_I)=\deg\pi_I,
\]
the Laurent polynomial $h_{x,y,z}/\pi_I$ has degree at
most zero. It is also bar-invariant, and hence must be
constant. This constant is precisely the coefficient of
$q^{a(z)}$ in $h_{x,y,z}$, which is the coefficient of
$t_z$ in $t_xt_y$ by the definition of the based ring.
This argument is due to Tanisaki and
Xi~\cite[proof of Thm.~4.3]{TX}.
\end{proof}

\begin{lem}[Vanishing of lower cells]\label{lem:lower-cell}
If the two-sided cell of $w$ is strictly below the cell
of shape $(k^r)$, then $C_w(1)$ acts by zero on $\mathcal V_x$.
\end{lem}

\begin{proof}
We proceed by induction on the two-sided cell order,
starting with the lowest cell. Let $\mathfrak c$ be a cell of shape $\mu$ strictly below
$(k^r)$. By~\cite{ShiOrder}, $\mu$ is strictly smaller than
$(k^r)$ in dominance order. In particular, $\mu$ has more
than $r$ rows, since every partition of $rk$ with at most
$r$ rows dominates $(k^r)$.

Let $d_I$ be the longest element of the parabolic subgroup
whose block sizes are the column lengths of $\mu$.
At least one of these blocks has more than $r$ slots.
Every word therefore has a repeated color in this block,
so averaging over the block gives zero. Thus $C_{d_I}(1)$
acts by zero on $\mathcal V_x$.

Under the correspondence of~\cite[Theorem~7.2]{KP},
suppose $t_w$ corresponds to $E_{TU}\chi$.
Let $S$ be the tabloid of $d_I$, and let $u$ and $v$
be the affine permutations corresponding to $E_{TS}$
and $E_{SU}\chi$, respectively. Then $u\sim_L d_I$
and $v\sim_R d_I$, and the matrix identity
\[
 E_{TS}\cdot E_{SU}\chi=E_{TU}\chi
\]
gives $t_ut_v=t_w$. By Lemma~\ref{lem:parabolic-cell} and its proof,
\[
 C_w\equiv \frac{C_uC_v}{\pi_I}=AC_{d_I}B
 \pmod{\text{strictly lower cells}}.
\]
At $q=1$ the right-hand side acts by zero on $\mathcal V_x$,
since $C_{d_I}(1)$ does. By induction on the two-sided cell
order, all the lower terms also act by zero. Hence $C_w(1)$
acts by zero, as desired.
\end{proof}

\begin{lem}[The rectangular corner]\label{lem:rectangular-corner}
Let $p=C_{d_P}(1)/|P|$, and for $0\leq j\leq r$ let $w_j$
be the longest element of the double coset $P\rho^jP$.
Then $p\mathcal V_x$ is one-dimensional and $w_j=(0,0,(1^j))$,
where $(1^j)$ is padded with zeros to length $r$. For every dominant
weight $\nu$, the following identity holds on $\mathcal V_x$:
\[
 \frac{C_{(0,0,\nu)}(1)}{|P|}=s_\nu(x)p.
\]
\end{lem}

\begin{proof}
Averaging over $P$ kills every word in which some block
contains a repeated color. In all other words each block
contains every color exactly once, and all such words have
the same average. Thus $p\mathcal V_x$ is one-dimensional.

Consider the action of $p\rho^jp$.
Rotating by $j$ slots sends the last $j$ colors of each
block to the next block. The resulting word survives the
second averaging if and only if each block receives the
same set of colors that it sends out. In other words, all
$k$ blocks must send the same $j$-element subset $S$ of
colors. Each color in $S$ crosses the seam once, contributing
$x_i$ after the cancellation of signs. For a given $S$,
the fraction of block orders that send precisely $S$ is
$\binom rj^{-k}$. Summing over all choices of $S$, we obtain
\begin{equation}\label{eq:corner-rotation}
 p\rho^jp
 =\binom rj^{-k}\sum_{\substack{S\subseteq[r]\\|S|=j}}
       \prod_{i\in S}x_i\,p
 =\binom rj^{-k}e_j(x)p.
\end{equation}

For example, take $r=k=2$ and $j=1$. The four words
surviving the first averaging are
\[
 12|12,\qquad 12|21,\qquad 21|12,\qquad 21|21,
\]
where the bars separate the blocks. After rotation by one
slot, only the first and last words survive the second
averaging: they contribute winding factors $x_2$ and $x_1$,
respectively. Thus $p\rho p=(x_1+x_2)p/4$.

We now identify the KL basis element corresponding
to~\eqref{eq:corner-rotation}. Put $Q=\rho^jP\rho^{-j}$
and $K=P\cap Q$. Both $P$ and $Q$ are standard parabolic
subgroups. Let $P^K$ be the set of shortest representatives
of the cosets $aK$ in $P$. Every element of $PQ$ can be
written uniquely as $ab$ with $a\in P^K$ and $b\in Q$,
and we have $\ell(ab)=\ell(a)+\ell(b)$.

Recall the parabolic formula
\[
 C_{d_H}=\sum_{u\in H}q^{\ell(u)-\ell(d_H)}T_u.
\]
Expanding $C_{d_P}$ using the cosets $aK$ and using
$C_{d_K}C_{d_Q}=\pi_K C_{d_Q}$, we obtain
\[
 \frac{C_{d_P}T_{\rho^j}C_{d_P}}{\pi_K}
 =\sum_{w\in P\rho^jP}q^{\ell(w)-\ell(w_j)}T_w.
\]
This expression is bar-invariant, its leading term is
$T_{w_j}$, and all other coefficients are strictly negative
powers of $q$. Thus
\[
 C_{w_j}=\frac{C_{d_P}T_{\rho^j}C_{d_P}}{\pi_K}.
\]

To compute $|K|$, note that the boundaries of the blocks
of $Q$ divide each block of $P$ into two pieces of sizes
$j$ and $r-j$. Hence $|K|=(j!(r-j)!)^k=|P|\binom rj^{-k}$.
Specializing at $q=1$ and using~\eqref{eq:corner-rotation},
we obtain
\begin{equation}\label{eq:corner-elementary}
 \frac{C_{w_j}(1)}{|P|}
 =\frac{|P|}{|K|}p\rho^jp
 =e_j(x)p.
\end{equation}

Since $w_j$ is the longest element of $P\rho^jP$, it has
all the parabolic descents of $d_P$ on both sides.
By the proof of Lemma~\ref{lem:parabolic-cell}, we can write
$C_{w_j}=AC_{d_P}=C_{d_P}B$. Thus $w_j$ lies weakly below
$d_P$ in both cell preorders. On the other hand,
\eqref{eq:corner-elementary} shows that $C_{w_j}(1)$ acts
nontrivially on $\mathcal V_x$. By Lemma~\ref{lem:lower-cell},
$w_j$ must belong to the same two-sided cell as $d_P$.
Lusztig's properties P9 and P10~\cite[Chs.~14--15]{Lusztig} now imply that
$w_j\sim_L d_P$ and $w_j\sim_R d_P$. Thus both tabloids
of $w_j$ are $0$.

It remains to determine the character label of $w_j$.
In window notation, $w_j$ sends the first $j$ positions
of each block to the last $j$ positions of the next block,
in reverse order. It sends the remaining positions to the
first $r-j$ positions of the same block, also in reverse order.
This gives an element of $P\rho^jP$ with all the required
left and right descents, hence its longest element.

By~\cite[Thm.~4.2]{KP}, the character label
of an element in the anti-canonical corner is obtained
by arranging the altitudes of a complete stream family
in decreasing order among streams of equal density.
The positions with a fixed residue modulo $r$ give one stream
of density $k$. For each of the first $j$ residues the last
block maps into the next period, giving altitude $1$.
The other $r-j$ streams have altitude $0$. Thus $w_j=(0,0,(1^j))$.

Write $s_\mu s_\nu=\sum_\lambda c_{\mu,\nu}^\lambda s_\lambda$.
By Lemma~\ref{lem:parabolic-cell}, the corresponding
based-ring multiplication gives
\[
 \frac{C_{(0,0,\mu)}C_{(0,0,\nu)}}{\pi_P}
 \equiv \sum_\lambda c_{\mu,\nu}^\lambda C_{(0,0,\lambda)}
 \pmod{\text{lower cells}}.
\]
By Lemma~\ref{lem:lower-cell}, the lower terms act by zero
on $\mathcal V_x$ at $q=1$. Since $\pi_P(1)=|P|$, we obtain
\[
 \frac{C_{(0,0,\mu)}(1)}{|P|}
 \frac{C_{(0,0,\nu)}(1)}{|P|}
 =\sum_\lambda c_{\mu,\nu}^\lambda
   \frac{C_{(0,0,\lambda)}(1)}{|P|}
\]
as operators on $\mathcal V_x$.

The zero weight gives the trivial character and $C_{d_P}(1)/|P|=p$.
Taking either weight to be zero in the product above shows that
multiplication by $p$ on either side fixes every normalized corner
operator. Restriction to $p\mathcal V_x$ therefore gives a unital
ring homomorphism
\[
 \Phi:R(GL_r)\longrightarrow\operatorname{End}(p\mathcal V_x),
 \qquad s_\nu\longmapsto
 \left.\frac{C_{(0,0,\nu)}(1)}{|P|}\right|_{p\mathcal V_x}.
\]
Since $s_{(1^j)}=e_j$, equation~\eqref{eq:corner-elementary} gives
$\Phi(e_j)=e_j(x)\operatorname{id}$. The characters
$e_1,\ldots,e_{r-1},e_r^{\pm1}$ generate $R(GL_r)$, so $\Phi$ is
evaluation at the winding variables. On all of $\mathcal V_x$
the normalized corner operator is therefore $s_\nu(x)p$.
\end{proof}

\begin{example}
Take $r=3$, $k=2$, and $j=1$, as in
Figure~\ref{fig:slot-rotate}. A word survives averaging
after rotation precisely when the two blocks send out
the same color. For each color this happens in $1/9$
of the block orders. Thus
\[
 p\rho p=\frac{x_1+x_2+x_3}{9}p.
\]
Here $|P|=36$ and $|K|=4$, so
\[
 \frac{C_{w_1}(1)}{36}=9p\rho p
 =(x_1+x_2+x_3)p.
\]

On the other hand, the longest element of $P\rho P$ is
\[
 w_1=[6,2,1\mid 9,5,4].
\]
Its three streams have window values $(6,9)$, $(2,5)$,
and $(1,4)$, respectively. Their altitudes are $1,0,0$,
so $w_1=(0,0,(1,0,0))$. The corresponding character is
$s_{(1,0,0)}=e_1$, in agreement with our rotation computation.
\end{example}

\begin{figure}[htbp]\centering
\begin{tikzpicture}
  \begin{scope}[x=.99cm,y=.98cm]
    \node[font=\small\bfseries,text=ink] at (1.67,2.55)
      {Rotate the six slots};
    \draw[lightink!68,dashed]
      (-.30,-.98)--(-.30,2.19) (3.64,-.98)--(3.64,2.19);
    \foreach \y in {1.93,1.07,.11,-.75}
      \draw[wire,thick] (1.67,{\y-.21})--(1.67,{\y+.21});
    \draw[colA,-{Stealth[length=3pt]},thick]
      (1.32,1.73) to[bend right=8] (2.02,1.28);
    \draw[colA,thick] (3.41,1.73)--(3.64,1.52);
    \draw[colA,-{Stealth[length=3pt]},thick]
      (-.30,1.52)--(-.05,1.29);
    \node[font=\scriptsize,text=colA,anchor=west] at (.03,1.48) {$x_1$};
    \draw[lightink,-{Stealth[length=3pt]}]
      (1.67,-.15)--(1.67,-.48);
    \foreach \x/\y/\c/\n in {
      0/1.93/B/2,.62/1.93/C/3,1.24/1.93/A/1,
      2.10/1.93/C/3,2.72/1.93/B/2,3.34/1.93/A/1,
      0/1.07/A/1,.62/1.07/B/2,1.24/1.07/C/3,
      2.10/1.07/A/1,2.72/1.07/C/3,3.34/1.07/B/2,
      0/.11/B/2,.62/.11/C/3,1.24/.11/A/1,
      2.10/.11/C/3,2.72/.11/A/1,3.34/.11/B/2,
      0/-.75/B/2,.62/-.75/B/2,1.24/-.75/C/3,
      2.10/-.75/A/1,2.72/-.75/C/3,3.34/-.75/A/1}
      \strandtoken{\x}{\y}{\c}{\n}
    \node[font=\scriptsize,text=colB] at (1.67,-1.18)
      {repeated colors};
  \end{scope}

  \begin{scope}[shift={(5.42cm,2.10cm)},x=.37cm,y=-.35cm]
    \node[font=\small\bfseries,text=ink] at (6.5,-1.29)
      {Three streams of $w_1$};

    \fill[wire!14] (.5,6.5) rectangle (12.5,9.5);
    \foreach \x in {1.5,2.5,...,11.5}
      \draw[wire!36,very thin] (\x,.5)--(\x,9.5);
    \foreach \y in {1.5,2.5,...,8.5}
      \draw[wire!36,very thin] (.5,\y)--(12.5,\y);
    \draw[wire] (.5,.5) rectangle (12.5,9.5);
    \foreach \x in {3.5,9.5}
      \draw[wire] (\x,.5)--(\x,9.5);
    \draw[wire] (.5,3.5)--(12.5,3.5);
    \draw[violet!80,dashed]
      (6.5,.5)--(6.5,9.5) (.5,6.5)--(12.5,6.5);

    \foreach \ra/\ca/\rb/\cb/\rc/\cc/\col/\altitude in {
      1/6/4/9/7/12/colA/1,
      2/2/5/5/8/8/colB/0,
      3/1/6/4/9/7/colC/0}{
      \draw[\col,line width=1.05pt] (\ca,\ra)--(\cb,\rb);
      \draw[\col!58,dotted,line width=1.05pt] (\cb,\rb)--(\cc,\rc);
      \fill[\col] (\ca,\ra) circle[radius=2.4pt]
                  (\cb,\rb) circle[radius=2.4pt];
      \fill[\col!58] (\cc,\rc) circle[radius=2.15pt];
      \draw[\col!40,very thin] ({\cc+.32},\rc)--(12.72,\rc);
      \node[font=\scriptsize,text=\col,anchor=west,inner sep=1pt]
        at (12.82,\rc) {altitude $\altitude$};
    }

    \foreach \a in {1,...,9}
      \node[font=\scriptsize,text=lightink] at (0,\a) {$\a$};
    \foreach \v in {1,...,12}
      \node[font=\scriptsize,text=lightink] at (\v,0) {$\v$};
    \node[font=\scriptsize,text=ink] at (0,0) {$a$};
    \node[font=\scriptsize,text=ink,anchor=west]
      at (12.65,0) {$w_1(a)$};
  \end{scope}
\end{tikzpicture}
\figcap{For $r=3$, $k=2$, and $j=1$, a one-slot rotation of two blocks (left)
and the three streams
of the longest element $w_1$ of $P\rho P$ (right). Each ball lies in
row $a$ and column $w_1(a)$. The dotted segments continue the streams
into the next period.}
\label{fig:slot-rotate}
\end{figure}

\begin{proof}[Proof of Theorem~\ref{thm:kl-trace}]
Assume first that $n\geq3$. Choose a nonzero vector $b\in p\mathcal V_x$.
For each tabloid $T$ of shape $(k^r)$, define a vector
$b_T=C_{(T,0,0)}(1)b\in\mathcal V_x$.
In the based ring, matrix multiplication gives
\[
 t_{(T,0,0)}t_{(0,0,\nu)}=t_{(T,0,\nu)}.
\]
By Lemma~\ref{lem:parabolic-cell}, the corresponding KL product
has the factor $\pi_P$, and its lower-cell terms act by zero
at $q=1$ by Lemma~\ref{lem:lower-cell}. Since $pb=b$ and $\pi_P(1)=|P|$,
Lemma~\ref{lem:rectangular-corner} gives
\begin{equation}\label{eq:cell-basis}
 C_{(T,0,\nu)}(1)b
 = C_{(T,0,0)}(1)\frac{C_{(0,0,\nu)}(1)}{|P|}b
 = s_\nu(x)b_T.
\end{equation}

We claim that the vectors $b_T$ form a basis of $\mathcal V_x$.
First, note that $\mathcal V_x$ is irreducible. Indeed, the
translation sending position $a$ to $a+n$ and fixing all
positions not congruent to $a$ modulo $n$ acts on a color word
by multiplication by $(-1)^{k-1}x_i$, where $i$ is the color
in position $a$. Since the $x_i$ are independent variables,
the simultaneous eigenspaces of these translations are
one-dimensional, one for each color word. Ordinary permutations
act transitively on these words, up to sign. Thus any nonzero
invariant subspace must contain all color words.
In particular, $b$ is a cyclic vector.

Since $b=pb$ and $p=C_{d_P}(1)/|P|$, we have
\[
 C_w(1)b=\frac{1}{|P|}\sum_z h_{w,d_P,z}(1)C_z(1)b.
\]
By the definition of the left cell preorder, every term
in this sum satisfies $z\leq_L d_P$. Since $b$ is cyclic,
the vectors $C_z(1)b$ with $z\leq_L d_P$ therefore span
$\mathcal V_x$.
By Lemma~\ref{lem:lower-cell}, the elements in strictly
lower two-sided cells act by zero. For the remaining
elements, Lusztig's property P9 gives $z\sim_L d_P$.
These are precisely the elements $(T,0,\nu)$, and
by~\eqref{eq:cell-basis} each $C_{(T,0,\nu)}(1)b$ is
a scalar multiple of $b_T$. Hence the vectors $b_T$
span $\mathcal V_x$. The number of tabloids of shape
$(k^r)$ is $n!/(k!)^r$, which is also the dimension of
$\mathcal V_x$. Thus the $b_T$ form a basis.

We can now compute the trace in this basis. Expanding
$C_wC_{(T,0,0)}$ gives
\[
 C_w(1)b_T=\sum_z h_{w,(T,0,0),z}(1)C_z(1)b.
\]
Every term has $z\leq_L (T,0,0)\sim_L d_P$. As before,
the lower two-sided cells act by zero and the remaining terms
have column tabloid $0$. Writing $z=(U,0,\nu)$ and
using~\eqref{eq:cell-basis}, we obtain
\[
 C_w(1)b_T=\sum_{U,\nu} h_{w,(T,0,0),(U,0,\nu)}(1)s_\nu(x)b_U.
\]
Taking the trace selects the terms with row tabloid $U=T$.
This gives~\eqref{eq:kl-trace}, and the desired Schur Laurent
positivity follows from the positivity of the KL structure
constants.

It remains to consider the small values of $n$.
With a single color, every simple reflection acts by $-1$.
Thus all positive-length KL basis elements act by zero,
while $\rho^h$ acts by multiplication by $x_1^h$.

For $n=r=2$, write $w=\rho^h\tau$, where $\tau$ belongs to
the infinite dihedral group. The KL recurrence gives
$C_\tau(1)=\sum_{y\leq\tau}y$.
Put $L=\ell(\tau)$. If $L>0$, the Bruhat interval $[1,\tau]$
contains two elements of each length $0<d<L$, and one
element of each of the lengths $0$ and $L$.

A term $\rho^h y$ contributes to the trace precisely when
its finite permutation is trivial, that is, when
$d=\ell(y)$ has the same parity as $h$. Its two winding
exponents sum to $h$ and differ in absolute value by $d$.
Its contribution is therefore
\[
 x_1^{(h+d)/2}x_2^{(h-d)/2}
 +x_1^{(h-d)/2}x_2^{(h+d)/2}.
\]
For $d=0$ the two monomials coincide, giving coefficient $2$
at the center. For each contributing length $0<d<L$ there
are two elements, giving coefficient $2$ for each of the
two monomials. If $d=L>0$ contributes, the coefficients are $1$.

Thus the monomial coefficients weakly increase toward
the center. Since for $a\geq b$ we have
\[
 s_{(a,b)}(x_1,x_2)
 =\sum_{i=0}^{a-b}x_1^{a-i}x_2^{b+i},
\]
the trace is a nonnegative integer linear combination
of Schur Laurent polynomials.
\end{proof}

\subsection{From the affine trace back to paths}

\begin{example}
Return to the matching $M$ in Figure~\ref{fig:swap}.
Let $M'$ be obtained from $M$ by matching the black vertices
in row $s=1$ to the left instead of to the right.
Relative to $D$, both matchings have vertical height $2$,
while their horizontal windings are $1$ and $0$, respectively.
In their superposition, all edges outside row $1$ that
belong to $M$ are doubled. The edges in row $1$ form a
single alternating cycle. Thus there are exactly two colorings
of the superposition, obtained by exchanging the two colors.
With heights measured from $D$, the winding enumerator is $x_1+x_2$.
The first occupied height on this line is $(-2,2)$, attained by the
all-left matching. Thus the normalization in~\eqref{eq:super} gives
$F_{\mm,\ell}=(x_1x_2)^2(x_1+x_2)$.

Let us recover this polynomial using our affine trace
construction. Place the seam just to the left of column $0$.
At the initial cut we have two arcs of multiplicity two.
Let $J_1=\{1,2\}$ and $J_2=\{3,4\}$ be the two blocks
of slots, and put
\[
 p=p_{J_1}p_{J_2}=\frac14(1+s_1)(1+s_3).
\]
This is also the initial projection $p_{\eta_0}$.

In row $1$, each of the two vertices $v_1,v_2$ receives
two colors and sends them out along different arcs, as shown
in Figure~\ref{fig:split-row}. By~\eqref{eq:vertex-operator},
each contributes $T_{v_i}=2p_{J_i}$, so together they give $4p$.
In every other row the two colors leave each vertex along
the same arc, so $T_{v_i}=\binom{2}{2}p_{J_i}=p_{J_i}$,
and the row contributes $p$.

The only seam crossing is that of an arc of multiplicity
one to the right, giving the operator $\rho$. Since $p^2=p$,
the product in~\eqref{eq:sweep-trace} becomes
\[
 U_s\cdots U_1p_{\eta_0}=4p\rho p.
\]
Using~\eqref{eq:corner-rotation} and $\operatorname{tr}(p)=1$,
we obtain
\[
 \operatorname{tr}_{\mathcal V_x}(4p\rho p)
 =\operatorname{tr}_{\mathcal V_x}(e_1(x)p)
 =e_1(x)=x_1+x_2,
\]
in agreement with our direct count.
\end{example}

\begin{figure}[htbp]\centering
\begin{tikzpicture}[x=1.12cm,y=.98cm,
  doubled/.style={draw=ink,line width=.8pt,double=white,double distance=1pt},
  single/.style={line width=1.45pt,line cap=round},
  seam/.style={lightink,densely dashed,thin}]
 \begin{scope}
   \draw[seam] (-.25,.45)--(-.25,2.55) (3.75,.45)--(3.75,2.55);
   \draw[wire,dotted] (-.25,.5)--(3.75,.5) (-.25,2.5)--(3.75,2.5);
   \draw[doubled] (.5,.5)--(1,1) (2.5,.5)--(3,1)
                  (0,2)--(.5,2.5) (2,2)--(2.5,2.5);
   \draw[single,colA] (1,1)--(2,2) (3,1)--(3.75,1.75)
                       (-.25,1.75)--(0,2);
   \draw[single,colB] (1,1)--(0,2) (3,1)--(2,2);
   \draw[colA,-{Stealth[length=4pt,width=3.7pt]}]
     (3.35,1.35)--(3.60,1.60);
   \foreach \j/\s in {1/1,3/1,0/2,2/2}
     \fill[ink] (\j,\s) circle[radius=2pt];
   \node[left,font=\small] at (-.39,1) {$s=1$};
   \node[left,font=\small] at (-.39,2) {$s=2$};
   \node[right,font=\small,text=colA] at (3.86,1.75) {$x_1$};
 \end{scope}
\end{tikzpicture}
\figcap{The contracted grid between the cuts at $s=\tfrac12$
and $s=\tfrac52$. The colors split at the two vertices of
row $1$ and come together again in row $2$. Blue and orange
correspond to $M$ and $M'$, respectively.}
\label{fig:split-row}
\end{figure}

\begin{proof}[Proof of Theorem~\ref{thm:pf}]
First consider the full toroidal grid, with heights measured
from $D$. For a fixed vertical height $k$, put
\[
 A_k^D(x)=\sum_{h(M)=(j,k)}\wt(M)x^j.
\]
Fix an edge monomial $\ew^\mm$ in $\prod_{i=1}^r A_k^D(x_i)$.
In the contracted grid, each arc $e$ has multiplicity $m_e$.
At the vertex corresponding to a domino $p\in D$, exactly
$r-m_p$ colors pass through the vertex. The remaining colors
use the domino $p$. Thus the colorings of the contracted
grid in Theorem~\ref{lem:trace} are in bijection with the
tuples of matchings contributing to $\ew^\mm$.
By that theorem, the coefficient of $\ew^\mm$ is Schur
Laurent-positive.

We now pass from the full grid to $G$ using
Lemma~\ref{lem:grid}. The specialization of the grid edge
weights to $0$, $1$, and the edge variables of $G$ preserves
coefficientwise Schur Laurent positivity. The lemma also
preserves differences of heights, so the horizontal line
in the grid corresponds to our chosen lattice line $\ell$.

It remains to normalize the heights along $\ell$.
Changing the origin amounts to multiplying the product
of the slice polynomials by a power of $x_1\cdots x_r$,
which preserves Schur Laurent positivity. Once we take
the first occupied point as the origin, all exponents
are nonnegative. On the other hand, if $\nu_r<0$,
then $s_\nu(x)$ contains a monomial with a negative
exponent. Such a monomial cannot cancel in a positive
expansion. Thus only ordinary Schur polynomials occur.

We have proved that the product $\prod_{i=1}^r A_\ell(x_i)$
has a Schur expansion with coefficients in $\N[\ew]$.
To see the equivalence with coefficientwise nonnegativity
of Toeplitz minors, we use the dual Cauchy identity, as
in~\cite[Lemma~2.1]{cylinder}.
The empty slice is immediate, so assume $a_0\ne0$.
Introduce a formal alphabet $y$ by setting
$e_j(y)=a_j/a_0$ for $j\geq1$.
The dual Cauchy identity gives
\[
 \prod_{i=1}^r A_\ell(x_i)
 =a_0^r\sum_\lambda s_\lambda(x)s_{\lambda'}(y),
\]
where $\lambda$ runs over partitions with at most $r$ parts.
By the dual Jacobi--Trudi identity, we obtain
\begin{equation}\label{eq:alternant}
 [s_\lambda]\prod_{i=1}^r A_\ell(x_i)
 =a_0^r s_{\lambda'}(y)
 =\det(a_{\lambda_i-i+j})_{1\leq i,j\leq r}.
\end{equation}
Thus every Schur coefficient is a Toeplitz minor.

Conversely, consider a Toeplitz minor with row indices
$I_1<\cdots<I_r$ and column indices $J_1<\cdots<J_r$.
If $J_i<I_i$ for some $i$, the minor vanishes.
Otherwise, put
\[
 \lambda_i=J_{r+1-i}+i+c,\qquad
 \mu_i=I_{r+1-i}+i+c,
\]
where $c$ is chosen so that $\lambda$ and $\mu$ are partitions.
By the skew dual Jacobi--Trudi identity,
\[
 \det(a_{J_j-I_i})_{1\leq i,j\leq r}
 =a_0^r s_{\lambda'/\mu'}(y).
\]
By the Littlewood--Richardson rule, $s_{\lambda'/\mu'}$
is a nonnegative integer linear combination of Schur
functions $s_{\nu'}$ with $\nu$ having at most $r$ parts.
Thus every Toeplitz minor is a nonnegative integer linear
combination of the Schur coefficients
in~\eqref{eq:alternant}.
\end{proof}

Theorem~\ref{lem:trace} also gives a positivity property
of characteristic polynomials of factorized loop matrices.
Such polynomials arise as spectral polynomials
of toric networks in the work of Inoue, Lam, and the
author~\cite{ILP}.

\begin{cor}[Totally nonnegative loop matrices]\label{cor:loop}
Let $N\geq2$ and let $g(t)$ be a finite product of diagonal
matrices, Chevalley generators, whirls, and shift matrices,
as defined in~\cite{LP}. Take all parameters of the factors
to be independent variables. For $0\leq k\leq N$, put
\[
 P_k(x)=[z^k]\det\left(I+z\,g((-1)^{k-1}x)\right).
\]
If $P_k(x)\ne0$, then after shifting its least exponent to
zero, its coefficients form a P\'olya frequency sequence
coefficientwise in the parameters.
\end{cor}

By~\cite[Theorem~2.6]{LP}, every matrix in
$GL_N(\mathbb R[t,t^{-1}])_{\geq0}$ admits such a factorization
with positive parameters. Thus for each such matrix the coefficients
of every nonzero $P_k$, shifted as above, form a numerical
P\'olya frequency sequence.

\begin{example}
Consider a product of two whirls of size two:
\[
 g(t)=
 \begin{pmatrix}1&a\\bt&1\end{pmatrix}
 \begin{pmatrix}1&c\\dt&1\end{pmatrix}
 =
 \begin{pmatrix}
 1+adt&a+c\\
 (b+d)t&1+bct
 \end{pmatrix}.
\]
We have
\[
 \det(I+zg(t))
 =1+z(2+(ad+bc)t)+z^2(1-abt)(1-cdt).
\]
After correcting the signs, we obtain
\[
 \begin{aligned}
 P_1(x)&=2+(ad+bc)x,\\
 P_2(x)&=1+(ab+cd)x+abcdx^2.
 \end{aligned}
\]
For instance, the first nontrivial Toeplitz minor for
$P_2(x)$ is
\[
 (ab+cd)^2-abcd=a^2b^2+abcd+c^2d^2,
\]
which has nonnegative coefficients.
\end{example}	

\begin{proof}[Proof of Corollary~\ref{cor:loop}]
Realize each factor of $g(t)$ as a directed network on
a cylinder, as in~\cite{LP}. Concatenating these networks
and gluing the two boundaries of the cylinder gives an
upward directed network on the torus. By~\eqref{eq:closed-path-count},
$P_k(x)$ counts closed families of disjoint paths with vertical
winding $k$, with $x$ recording their horizontal winding.

Theorem~\ref{lem:trace} gives Schur Laurent positivity
of $\prod_{i=1}^r P_k(x_i)$ coefficientwise in the arc
weights. Specializing the unweighted arcs to weight $1$,
normalizing the least exponent, and applying the dual
Cauchy identity as in the proof of Theorem~\ref{thm:pf}
gives the desired result.
\end{proof}

\papersection{\texorpdfstring{$e$}{e}-positivity in two colors}\label{sec:two}

\begin{prop}\label{prop:two}
Conjecture~\ref{conj:line} holds for $r=2$ on every lattice line.
\end{prop}

\begin{proof}
Fix a superposition of two matchings. Apart from doubled edges,
it consists of disjoint alternating cycles. All colorings are
obtained by switching the two colors independently on these
cycles, as in the classical double-dimer model~\cite{Kenyon}.
Switching on a contractible cycle does not change either height.
Every noncontractible simple cycle represents a primitive
homology class. Since the cycles are disjoint, their intersection
numbers are zero, so all noncontractible cycles represent the
same primitive class $v'$ up to sign.

Let $c$ and $c_0$ be the numbers of noncontractible and
contractible cycles, respectively. Suppose $c>0$.
Choose a sign for $v'$ and start with a coloring in which
the height of the first matching is as small as possible
in the direction of $v'$. Denote this height by $b$.
Switching colors on any $j$ of the noncontractible cycles
gives the two heights
\[
 b+jv',\qquad b+(c-j)v'.
\]

First suppose that the line $b+\Z v'$ coincides with $\ell$.
Choose $v'=v$ and write $b=h_*+d_0v$. All colorings are
allowed, and their winding polynomial is
\[
 2^{c_0}(x_1x_2)^{d_0}(x_1+x_2)^c
 =2^{c_0}e_2^{d_0}e_1^c.
\]
If the two lines are parallel but distinct, no coloring
is allowed.

If the two lines are not parallel, both matching heights
must coincide at their intersection, as illustrated in
Figure~\ref{fig:two}. Thus all allowed colorings give the
same monomial $(x_1x_2)^d=e_2^d$, where $d$ is the position
of the intersection along $\ell$. If $c=0$, switching
colors does not change the heights, and we again obtain
either zero or a positive integer multiple of a power of
$e_2$. In all cases the winding polynomial is $e$-positive.
\end{proof}

\begin{figure}[htbp]\centering
\begin{tikzpicture}
\begin{scope}[shift={(0,.31)},x=1.05cm,y=1.12cm]\doubletorus\end{scope}
\begin{scope}[shift={(5.65,2.10)},x=1.18cm,y=.9cm]\profileline{0}\end{scope}
\begin{scope}[shift={(5.65,.20)},x=1.18cm,y=.9cm]\profileline{1}\end{scope}
\end{tikzpicture}
\figcap{Switching colors on two noncontractible cycles gives
four colorings. The horizontal slice keeps all four, while
the transverse slice keeps only two.}
\label{fig:two}
\end{figure}

The same argument recovers the segment case of the full-support theorem
of Ibeas Mart\'in~\cite[Theorem~10]{Ibeas}. Namely, every lattice point between
two realized heights is itself realized. Indeed, given two matchings of heights
$h$ and $h+av$, with $a>0$, at least $a$ of their alternating
cycles contribute $+v$ to the height difference. Switching
colors on these cycles one at a time gives matchings at every
intermediate height.

\FloatBarrier

\end{document}